\documentclass[11pt]{article}

\usepackage[margin=1in]{geometry}
\usepackage{amsmath,amssymb,amsthm,mathtools}
\usepackage{needspace}
\usepackage{enumitem}
\usepackage{booktabs}
\usepackage{float}
\usepackage{placeins}
\usepackage{tikz}
\usepackage[hidelinks]{hyperref}
\hypersetup{
  pdftitle={Probabilistic metric dimension of graphs},
  pdfauthor={Jesse Geneson; Haojun Lu; Kyle Worley}
}

\theoremstyle{plain}
\newtheorem{theorem}{Theorem}[section]
\newtheorem{lemma}[theorem]{Lemma}
\newtheorem{proposition}[theorem]{Proposition}
\newtheorem{corollary}[theorem]{Corollary}
\newtheorem{conjecture}[theorem]{Conjecture}

\theoremstyle{definition}
\newtheorem{definition}[theorem]{Definition}
\newtheorem{example}[theorem]{Example}
\newtheorem{question}[theorem]{Question}

\theoremstyle{remark}
\newtheorem{remark}[theorem]{Remark}

\newcommand{\E}{\ensuremath{\mathbb{E}}}
\newcommand{\Prb}{\ensuremath{\mathbb{P}}}
\newcommand{\N}{\ensuremath{\mathbb{N}}}
\newcommand{\Z}{\ensuremath{\mathbb{Z}}}
\newcommand{\pdim}{\operatorname{pdim}}
\newcommand{\pdimwo}{\operatorname{pdim}^{\mathrm{wo}}}
\newcommand{\edim}{\operatorname{edim}}
\newcommand{\mdim}{\operatorname{mdim}}
\newcommand{\Var}{\operatorname{Var}}

\title{Probabilistic metric dimension of graphs}
\author{%
  Jesse Geneson\thanks{Department of Mathematics and Statistics,
    San Jos\'e State University, San Jos\'e, CA, USA.\newline
    Email: \href{mailto:geneson@gmail.com}{\texttt{geneson@gmail.com}}.}
  \and
  Haojun Lu\thanks{Email:
    \href{mailto:research@haojunlu.com}{\texttt{research@haojunlu.com}}.}
  \and
  Kyle Worley\thanks{Department of Mathematics and Statistics,
    San Jos\'e State University, San Jos\'e, CA, USA.\newline
    Email: \href{mailto:kyle.worley@sjsu.edu}{\texttt{kyle.worley@sjsu.edu}}.}
}
\date{}

\begin{document}

\maketitle

\begin{abstract}
We obtain formulas and sharp bounds for the expected number of independent,
uniformly sampled vertices needed to resolve a graph, with repetition
allowed. We consider standard, edge, and mixed resolution. Applying
coupon-collector formulas to counts of non-resolving sets, we compute these
expectations for several graph families. For a tree $T$ with $n\ge2$
vertices and $\ell$ leaves, the mixed expectation is $nH_\ell$, where
$H_\ell$ is the $\ell$-th harmonic number. We obtain exact mixed-cycle
formulas whose values tend to $5$ as the order tends to infinity. We also
derive formulas and bounds for disjoint unions and characterize equality in
extremal bounds. Among connected graphs of a fixed order, paths uniquely
minimize the standard and edge expectations, and complete graphs uniquely
maximize the standard expectation. The edge and mixed maxima have additional
equality cases, while paths do not minimize the mixed expectation for orders
at least four. For each notion, computing the expectation exactly is
\#P-hard, and $(n-1)!$ times the expectation is a \#P-complete function of
the graph. The same construction gives \#P-completeness for counting all
resolving sets and for counting resolving sets of a supplied size $k$.
Counting minimum resolving sets is \#P-hard for each notion.
\end{abstract}



\section{Introduction}\label{sec:intro}

A set $S$ of vertices of a connected graph $G$ is \emph{resolving} if every
vertex of $G$ is uniquely determined by its vector of distances to the
vertices of $S$. The minimum size of a resolving set is the \emph{metric
dimension} $\dim(G)$, introduced independently by Slater~\cite{Slater1975}
and by Harary and Melter~\cite{HararyMelter1976}. Metric dimension has been
studied extensively, with applications to robot navigation
\cite{KhullerRaghavachariRosenfeld1996} and chemistry
\cite{ChartrandErohJohnsonOellermann2000}; see the surveys
\cite{TillquistFrongilloLladser2023,KuziakYero2021Survey}. Two variants
replace the objects that must be distinguished: the \emph{edge metric
dimension} $\edim(G)$ requires distinct distance vectors for all edges
\cite{KelencTratnikYero2018}, and the \emph{mixed metric dimension}
$\mdim(G)$ requires distinct vectors for all vertices and edges together
\cite{KelencKuziakTaranenkoYero2017}.

Worley~\cite{worley2026probabilistic} introduced probabilistic metric
dimension and its edge and mixed variants under repeated uniform sampling.
Instead of choosing an optimal set of landmarks, one places landmarks at
uniformly random vertices, one at a time and with repetition allowed, and asks
for the expected number of placements until the landmarks form a resolving
set. The thesis computed these expectations for several basic families and
proved general upper bounds; it left exact formulas for mixed cycles and
general trees as directions for further study. We develop a general framework
based on resolving-set profiles, obtain formulas for arbitrary trees, and
resolve the mixed-cycle problem.

\subsection*{Main results}

\begin{enumerate}[label=(\arabic*)]
\item \emph{The common tool} (Theorem~\ref{thm:closed}). For a graph $G$ of order $n$ and any of the three notions $\ast$, let $N_k^\ast$ be the number of non-resolving $k$-subsets of $V(G)$. Applying the coupon-collector formula for hypergraph transversals of Wild, Janson, Wagner, and Laurie~\cite{WildJansonWagnerLaurie2013}, we obtain
\[
\pdim_\ast(G)=\sum_{k=0}^{n-1}\frac{n}{n-k}\cdot\frac{N_k^\ast}{\binom nk}.
\]
The same source gives the analogues for sampling without replacement and for
the variance of the stopping time (Sections~\ref{subsec:wo}
and~\ref{subsec:variance}).
\item \emph{Trees, mixed cycles, and other families}
(Section~\ref{sec:families}). For an arbitrary tree we determine the full
resolving profile in all three notions; in particular, every tree $T$ with
$n$ vertices and $\ell$ leaves has $\pdim_m(T)=nH_\ell$. We give two proofs of the formula for $\pdim_m(C_n)$, settling the problem posed in~\cite[Section~3]{worley2026probabilistic}. The first uses an absorbing Markov chain and the second counts words. We also recover the known formulas for paths, complete graphs, and cycles and obtain new formulas for complete multipartite graphs with at least two vertices in each part.
\item \emph{Disjoint unions} (Section~\ref{sec:union}). The resolving
polynomial is multiplicative over disjoint unions, except when both parts
contain an isolated vertex (for the standard and mixed notions) or a
$K_2$-component (for the edge notion). When the product formula holds, the orders and expectations of the parts determine the expectation of the union up to a factor of $2$. Even with the orders fixed, the expectations of the parts need not determine the expectation of the union exactly.
\item \emph{Extremal results} (Section~\ref{sec:extremal}). Among connected
graphs of order $n$, $\pdim(P_n)\le\pdim(G)\le\pdim(K_n)$, with equality
exactly at $P_n$ and $K_n$. The path also uniquely minimizes $\pdim_e$, although the maximum is attained by many graphs for both the edge and mixed variants. For $n\ge4$, $\pdim_m(C_n)<\pdim_m(P_n)$. We conjecture that the cycle uniquely minimizes $\pdim_m$ among connected graphs of order $n\ge4$. In Section~\ref{sec:open} we show that for every $d\ge5$, the hypercube $Q_d$ has more mixed resolving sets of size $2^{d-1}$ than the cycle $C_{2^d}$. Thus the coefficientwise comparison in Lemma~\ref{lem:monotone} cannot prove the conjecture directly.
\item \emph{Complexity} (Section~\ref{sec:complexity}). For each notion,
the scaled expectation $(n-1)!\,\pdim_\ast(G)$ is \#P-complete
(Theorem~\ref{thm:sharp-p}). The proof varies the number of spare centres
in a common graph construction to recover the total count of resolving
sets from exact expectation queries. The same construction proves
\#P-completeness of the total count and of the count $R_k^\ast(G)$ at a
size $k$ supplied as part of the input. The size-specific reduction uses
$k$ equal to the minimum resolving-set size, so counting bases is
\#P-hard on connected graphs for all three notions.
\end{enumerate}

Table~\ref{tab:summary} collects the closed forms of
Section~\ref{sec:families}. Throughout, $H_m=\sum_{i=1}^m 1/i$ denotes the
$m$-th harmonic number.

\begin{table}[ht]
\centering
\caption{Probabilistic metric dimensions of the families treated in
Section~\ref{sec:families} (sampling with replacement).}
\label{tab:summary}
\footnotesize
\setlength{\tabcolsep}{3pt}
\renewcommand{\arraystretch}{1.6}
\begin{tabular}{@{}llll@{}}
\toprule
$G$ & $\pdim(G)$ & $\pdim_e(G)$ & $\pdim_m(G)$\\
\midrule
$P_n$, $n\ge3$ & $\frac{2n-3}{n-1}$ & $\frac{2n-3}{n-1}$ & $\frac{3n}{2}$\\
$C_{2k+1}$, $k\ge1$ & $\frac{4k+1}{2k}$ & $\frac{4k+1}{2k}$ & $5+\frac{1}{k(k+1)}$\\
$C_{2k}$, $k\ge2$ & $\frac{2k-1}{k-1}$ & $\frac{2k-1}{k-1}$ & $5+\frac1{k-1}-\frac1{2k-1}-\frac4{k+1}$\\
$K_n$, $n\ge3$ & $n(H_n-1)$ & $n(H_n-1)$ & $nH_n$\\
$K_{a,b}$, $a,b\ge3$ & $N(H_N-1)-\frac{ab}{N-1}$ & $N(H_N-1)-\frac{ab}{N-1}$ & $N(H_N-1)-\frac{ab}{N-1}$\\
$K_{2,b}$, $b\ge2$ & $N(H_N-1)-\frac{2b}{N-1}$ & $N(H_N-1)-\frac{2b}{N-1}$ & $N(H_N-1)$\\
$K_{a_1,\dots,a_r}$, $r\ge3$, $a_i\ge2$ & $NH_N-\sum_{j=1}^{r}\frac{e_j(a)}{\binom{N-1}{j-1}}$ & $N(H_N-1)$ & $N(H_N-1)$\\
nonpath tree $T$, $\ell$ leaves & Theorem~\ref{thm:tree-std} & Theorem~\ref{thm:tree-std} & $nH_\ell$\\
$K_{1,\ell}$, $\ell\ge2$ & $(\ell+1)(H_\ell-1)$ & $(\ell+1)(H_\ell-1)$ & $(\ell+1)H_\ell$\\
\bottomrule
\end{tabular}

\smallskip
\begin{minipage}{\linewidth}
\footnotesize Here $N$ is the order of the complete multipartite graph and
$e_j(a)$ is the $j$-th elementary symmetric polynomial of the part sizes.
\end{minipage}
\end{table}

\paragraph{Formal verification}
The Lean~4 formalization~\cite{Lu2026LeanPDim} uses Mathlib and CSLib. It
verifies the theorems and lemmas in
Sections~\ref{sec:prelim}--\ref{sec:extremal} and~\ref{sec:open}, along with
the \#P-completeness statements on general inputs in
parts~\textup{(i)}--\textup{(iii)} of Theorem~\ref{thm:sharp-p}. For
Theorem~\ref{thm:cycle-mixed} it verifies both the proof given there and the
word-counting argument of Remark~\ref{rem:cycle-words}. It also verifies
the count of resolving sets in the construction
of~\cite[Section~3]{BergougnouxDefrainMcInerney2025} given in
Section~\ref{sec:complexity}, together with the padding identity. It contains
no \texttt{sorry}, \texttt{admit}, or project-specific axiom declarations. 

\subsection*{Organization}
In Section~\ref{sec:prelim} we define the three probabilistic metric dimensions and describe the marking process. In Section~\ref{sec:closed} we express each expectation as a weighted sum of the numbers of non-resolving sets of each size. We obtain formulas for several families of graphs in Section~\ref{sec:families} and for disjoint unions in Section~\ref{sec:union}. Since all the weights in the sum are positive, we can obtain sharp bounds by comparing the non-resolving profiles of graphs of the same order. We do this in Section~\ref{sec:extremal}. In Section~\ref{sec:complexity} we use the connection between counting and expectation in the other direction. For each of the three notions, we show how to count the vertex covers of an arbitrary graph by computing the expectation for a family of connected graphs. We conclude in Section~\ref{sec:open} with several open problems, including the conjecture that $C_n$ uniquely minimizes $\pdim_m$ among connected graphs of order $n\ge4$.

\FloatBarrier

\section{Preliminaries}\label{sec:prelim}

\subsection{Resolving sets}

Unless stated otherwise, $G=(V(G),E(G))$ is a finite, simple, connected graph
of order $n\ge2$, and $d(u,v)=d_G(u,v)$ is the shortest-path distance. For an
edge $e=xy$ and a vertex $s$ we put $d(s,e)=\min\{d(s,x),d(s,y)\}$. For
$S\subseteq V(G)$ and an element $x\in V(G)\cup E(G)$, the \emph{code} of $x$
with respect to $S$ is the vector $(d(s,x))_{s\in S}$. We say that $S$
\emph{distinguishes} $x$ and $y$ if their codes differ.

A set $S\subseteq V(G)$ is
\begin{itemize}
\item \emph{resolving} if it distinguishes every pair of distinct vertices
\cite{Slater1975,HararyMelter1976};
\item \emph{edge resolving} if it distinguishes every pair of distinct edges
\cite{KelencTratnikYero2018};
\item \emph{mixed resolving} if it distinguishes every pair of distinct
elements of $V(G)\cup E(G)$ \cite{KelencKuziakTaranenkoYero2017}.
\end{itemize}
The minimum sizes of such sets are $\dim(G)$, $\edim(G)$, and $\mdim(G)$.
We use the symbol $\ast$ for any one of the three notions, write
$\mathcal R_G^\ast$ for the family of $\ast$-resolving sets, and omit the
symbol for the standard notion; the superscripts $e$ and $m$ refer to the edge
and mixed notions. A set that is not $\ast$-resolving is \emph{$\ast$
non-resolving}. We write
\[
R_k^\ast(G)=\bigl|\{S\in\mathcal R_G^\ast:|S|=k\}\bigr|,
\qquad
N_k^\ast(G)=\binom nk-R_k^\ast(G)
\qquad(0\le k\le n),
\]
and call $(N_0^\ast,\dots,N_n^\ast)$ the \emph{non-resolving profile} of $G$.
Every mixed resolving set is both resolving and edge resolving
(cf.~\cite{KelencKuziakTaranenkoYero2017}), so
\begin{equation}\label{eq:mixed-contained}
\mathcal R_G^m\subseteq\mathcal R_G\cap\mathcal R_G^e .
\end{equation}

\begin{proposition}\label{prop:upward}
For each notion $\ast$, the family $\mathcal R_G^\ast$ is upward closed: if
$S\in\mathcal R_G^\ast$ and $S\subseteq T\subseteq V(G)$, then
$T\in\mathcal R_G^\ast$. Equivalently, the non-resolving sets form a
downward-closed family.
\end{proposition}

\begin{proof}
A landmark $s\in S$ that distinguishes $x$ and $y$ also lies in $T$.
\end{proof}

We use the following classical facts. For a connected graph $G$ of order
$n\ge2$: $\dim(G)=1$ if and only if $G\cong P_n$, and $\dim(G)=n-1$ if and
only if $G\cong K_n$ \cite{ChartrandErohJohnsonOellermann2000,KhullerRaghavachariRosenfeld1996};
for $n\ge3$, $\edim(G)=1$ if and only if $G\cong P_n$
\cite{KelencTratnikYero2018}; and $\mdim(G)\ge2$, with $\mdim(G)=2$ if and
only if $G\cong P_n$ \cite{KelencKuziakTaranenkoYero2017}.

Two simple lemmas will be used repeatedly. The first says that an
automorphism fixing the landmarks gives each element and its image the same
distance vector on the landmark set. For vertices this is the classical fact
that every resolving set is a determining
set~\cite{Boutin2006,ErwinHarary2006}, see
also~\cite[Proposition~2]{CaceresGarijoPuertasSeara2010}; the same argument
applies to edges.

\begin{lemma}\label{lem:automorphism}
Let $\varphi$ be an automorphism of $G$ that fixes every vertex of
$S\subseteq V(G)$. Then every element $x\in V(G)\cup E(G)$ has the same code
as $\varphi(x)$. In particular, if $\varphi$ moves a vertex then $S$ is not
resolving, and if $\varphi$ moves an edge then $S$ is neither edge resolving
nor mixed resolving.
\end{lemma}

\begin{proof}
For $s\in S$ we have $d(s,\varphi(x))=d(\varphi(s),\varphi(x))=d(s,x)$.
\end{proof}

The second lemma describes the sets that omit a single vertex. Following
\cite{KelencKuziakTaranenkoYero2017}, a neighbour $v$ of $w$ is a
\emph{maximal neighbour} of $w$ if $N[w]\subseteq N[v]$, where
$N[\cdot]$ denotes the closed neighbourhood. The lemma is essentially due to
Kelenc, Kuziak, Taranenko, and Yero: its mixed part is contained in their
proof that $\mdim(G)=n$ if and only if every vertex has a maximal
neighbour~\cite{KelencKuziakTaranenkoYero2017}. We include a short proof.

\begin{lemma}\label{lem:co-singleton}
Let $w\in V(G)$ and $S=V(G)\setminus\{w\}$. Then $S$ is resolving and edge
resolving. Moreover, $S$ is mixed resolving if and only if $w$ has no maximal
neighbour.
\end{lemma}

\begin{proof}
For $x\in V(G)\cup E(G)$, let $Z(x)=\{s\in S:d(s,x)=0\}$ be the set of
coordinates in which the code of $x$ vanishes. A vertex $s\ne w$ has
$Z(s)=\{s\}$ and $Z(w)=\varnothing$; an edge $st$ with $s,t\ne w$ has
$Z(st)=\{s,t\}$, and an edge $sw$ has $Z(sw)=\{s\}$. Hence distinct vertices
have distinct zero sets, distinct edges have distinct zero sets, and the only
pairs of elements with equal zero sets are the pairs $\{v,vw\}$ with $v$ a
neighbour of $w$. This proves the first claim.

A landmark $z\in S$ distinguishes $v$ from $vw$ if and only if
$d(z,w)<d(z,v)$. Suppose first that $v$ is a maximal neighbour of $w$ and let
$z\ne w$. The vertex $u$ preceding $w$ on a shortest $z$--$w$ path lies in
$N(w)\subseteq N[v]$, so $d(z,v)\le d(z,u)+1=d(z,w)$; thus no landmark
distinguishes $v$ from $vw$. Conversely, if no $z\in S$ satisfies
$d(z,w)<d(z,v)$, then every $z\in N(w)\setminus\{v\}$ satisfies
$d(z,v)\le d(z,w)=1$, so $N(w)\subseteq N[v]$, and $v$ is a maximal neighbour
of $w$.
\end{proof}

Consequently $\dim(G),\edim(G)\le n-1$, and $\mdim(G)=n$ if and only if every
vertex of $G$ has a maximal neighbour; the latter is a theorem of Kelenc,
Kuziak, Taranenko, and Yero~\cite{KelencKuziakTaranenkoYero2017}.

\subsection{Probabilistic metric dimension}

Following Worley~\cite[Definitions~2.1, 2.14, and~2.26]{worley2026probabilistic},
we define the three probabilistic parameters through repeated independent
uniform sampling.

\begin{definition}\label{def:pdim}
Let $s_1,s_2,\dots$ be independent uniformly random vertices of $G$, let
$S_0=\varnothing$ and $S_t=\{s_1,\dots,s_t\}$, and fix a notion $\ast$. The
\emph{stopping time} is
\[
M^\ast=\min\{t\ge0:S_t\in\mathcal R_G^\ast\},
\]
and the \emph{probabilistic ($\ast$-)metric dimension} of $G$ is
$\pdim_\ast(G)=\E[M^\ast]$. We write $\pdim(G)$, $\pdim_e(G)$, and
$\pdim_m(G)$ for the standard, edge, and mixed versions.
\end{definition}

Worley takes the minimum over $t\ge1$. We allow $t=0$, so $M^\ast=0$ when the empty set is already $\ast$-resolving. For connected graphs this happens only for $K_1$, and for the edge notion also for $K_2$, whose single edge needs no landmark. For $n=2$ the only connected graph is $P_2=K_2$, and $\pdim(P_2)=1$, $\pdim_e(P_2)=0$, and $\pdim_m(P_2)=3$. Unless otherwise stated, we assume $n\ge3$ whenever the edge notion is involved. The full vertex set is always $\ast$-resolving, so $M^\ast$ is finite almost surely and $N_n^\ast(G)=0$.

\subsection{The marking process as an absorbing Markov chain}\label{subsec:chain}

Identify $V(G)$ with an $n$-element set $V$. The process $(S_t)_{t\ge0}$ is
a Markov chain on the Boolean lattice $2^{V}$, started at $\varnothing$, with
transition probabilities
\[
P(S,S)=\frac{|S|}{n},
\qquad
P(S,S\cup\{v\})=\frac1n\quad(v\notin S).
\]
The chain only moves upward in the inclusion order. By
Proposition~\ref{prop:upward}, once it enters $\mathcal R_G^\ast$ it never
leaves, so we may declare the $\ast$-resolving sets absorbing. Then $M^\ast$ is the hitting time of $\mathcal R_G^\ast$. For each $S\subseteq V$, let $h(S)$ be the expected number of additional draws needed to obtain a $\ast$-resolving set if we start with exactly the vertices of $S$ marked. Conditioning on the first draw gives
\begin{equation}\label{eq:hitting}
h(S)=0\quad(S\in\mathcal R_G^\ast),
\qquad
h(S)=1+\frac{|S|}{n}h(S)+\frac1n\sum_{v\notin S}h(S\cup\{v\})
\quad(S\notin\mathcal R_G^\ast),
\end{equation}
with $\pdim_\ast(G)=h(\varnothing)$. The transient part of the transition
matrix is upper triangular with diagonal entries $|S|/n<1$, so the system
has a unique solution.

\begin{remark}\label{rem:resolving-language}
View $V(G)$ as an alphabet $\Sigma$, so that the draws $s_1s_2\cdots$
of Definition~\ref{def:pdim} form a random word. Call a finite word
$\ast$-resolving if its letters form an $\ast$-resolving set. Writing
$\Sigma^*v\Sigma^*$ for the words in which $v$ occurs, the
$\ast$-resolving words form the language
\[
L_G^\ast=\bigcap_{\{x,y\}}\ \bigcup_{v:\,d(v,x)\ne d(v,y)}\Sigma^*v\Sigma^*,
\]
where $\{x,y\}$ runs over the pairs of distinct elements that
$\ast$-resolution must distinguish. Thus $M^\ast$ is the length of the
shortest prefix of $s_1s_2\cdots$ in $L_G^\ast$, and $\pdim_\ast(G)$ is
its expected value. In formal language theory, $L_G^\ast$ is piecewise
testable~\cite{Simon1975}: membership depends only on which letters
occur.
\end{remark}

\section{The closed formula}\label{sec:closed}

\subsection{Expectation from the non-resolving profile}

For each pair $\{x,y\}$ that must be distinguished under $\ast$, let
$G_{\{x,y\}}=\{s\in V(G):d(s,x)\ne d(s,y)\}$ be the set of landmarks that
distinguish that pair. A set is $\ast$-resolving if and only if it meets
every $G_{\{x,y\}}$, so $\mathcal R_G^\ast$ is exactly the family of
transversals of the hypergraph $\{G_{\{x,y\}}\}$ on $V(G)$, and $N_k^\ast(G)$
counts the $k$-sets that are not transversals. In the notation
of~\cite{WildJansonWagnerLaurie2013}, the probability that $k$ distinct
uniformly chosen vertices form a transversal is
$q_k=1-N_k^\ast(G)/\binom nk$. Applying Wild, Janson, Wagner, and
Laurie~\cite[Theorem~2]{WildJansonWagnerLaurie2013} to these sets gives the
following formula. If $\varnothing\in\mathcal R_G^\ast$, then $M^\ast=0$ and
every $N_k^\ast(G)$ vanishes, so the formula also holds in that case.

\begin{theorem}\label{thm:closed}
Let $G$ be a graph of order $n$ and $\ast$ one of the three notions. Then
\[
\pdim_\ast(G)
=\sum_{k=0}^{n-1}\frac{n}{n-k}\cdot\frac{N_k^\ast(G)}{\binom nk}.
\]
\end{theorem}

For $0\le k<n$, the first $k$ distinct vertices drawn form a uniformly random $k$-subset of $V(G)$, so the probability that they do not $\ast$-resolve $G$ is $N_k^\ast(G)/\binom nk$. Once $k$ distinct vertices have been drawn, the expected number of additional draws until a new vertex appears is $n/(n-k)$.

We include a short derivation from the hitting-time
system~\eqref{eq:hitting}, which we use again for the mixed cycle in
Section~\ref{subsec:cycle}.

\begin{proof}
Let $h$ be the solution of~\eqref{eq:hitting}. For a non-absorbing $S$ with
$|S|=k$, rearranging~\eqref{eq:hitting} gives
\[
h(S)=\frac{n}{n-k}+\frac{1}{n-k}\sum_{v\notin S}h(S\cup\{v\}).
\]
Let $X_k$ be the sum of $h(S)$ over the non-absorbing $k$-sets $S$. Summing
the identity over these sets, each non-absorbing $(k+1)$-set appears exactly
$k+1$ times in the double sum (once for each of its $k$-subsets, all of
which are non-absorbing by Proposition~\ref{prop:upward}), while absorbing
sets contribute $0$. Hence
\[
X_k=\frac{n}{n-k}N_k^\ast+\frac{k+1}{n-k}X_{k+1}.
\]
Dividing by $\binom nk$ and using $\binom n{k+1}=\binom nk\frac{n-k}{k+1}$,
\[
\frac{X_k}{\binom nk}=\frac{n}{n-k}\cdot\frac{N_k^\ast}{\binom nk}
+\frac{X_{k+1}}{\binom n{k+1}}.
\]
Since $X_n=0$, telescoping from $k=0$ gives
$\pdim_\ast(G)=h(\varnothing)=X_0=\sum_{k=0}^{n-1}\frac{n}{n-k}\frac{N_k^\ast}{\binom nk}$.
\end{proof}

A first consequence: all three parameters are positive linear functionals of
their profiles, so they respect coefficientwise comparisons.

\begin{proposition}\label{prop:mixed-dominates}
For every connected graph $G$,
\[
\pdim_m(G)\ge\max\{\pdim(G),\pdim_e(G)\}.
\]
\end{proposition}

\begin{proof}
By~\eqref{eq:mixed-contained}, $N_k^m(G)\ge N_k(G)$ and
$N_k^m(G)\ge N_k^e(G)$ for every $k$. All coefficients in
Theorem~\ref{thm:closed} are positive.
\end{proof}

\subsection{The resolving polynomial}\label{subsec:poly}

The closed formula only needs the numbers $R_k^\ast$, so it is convenient
to collect them in a polynomial. The \emph{$\ast$-resolving polynomial} and
its non-resolving companion are
\[
\mathcal R_G^\ast(z)=\sum_{k=0}^nR_k^\ast(G)z^k,
\qquad
\mathcal N_G^\ast(z)=\sum_{k=0}^nN_k^\ast(G)z^k=(1+z)^n-\mathcal R_G^\ast(z).
\]
For the standard notion this is the resolving polynomial of a graph. Salman,
Chaudhry, and Javaid~\cite{SalmanChaudhryJavaid2014} studied the standard
resolving polynomial; computations for other graph families appear
in~\cite{AliSalmanHuang2016,Khasraw2021}, and closed forms and functional
equations for it are asked for in~\cite[Section~3.8,
item~(6)]{Geneson2025Prompt}. Its
lowest nonzero degree is $\dim(G)$, and similarly for $\edim$ and $\mdim$. For
a polynomial $P(z)=\sum_{k=0}^np_kz^k$ define the linear functionals
\[
\mathsf C_n(P)=\sum_{k=0}^{n-1}\frac{n}{n-k}\cdot\frac{p_k}{\binom nk}
=\sum_{k=0}^{n-1}\frac{p_k}{\binom{n-1}{k}},
\qquad
\mathsf W_n(P)=\sum_{k=0}^{n-1}\frac{p_k}{\binom nk}.
\]
Theorem~\ref{thm:closed} says $\pdim_\ast(G)=\mathsf C_n(\mathcal N_G^\ast)$.
Since $\mathsf C_n((1+z)^n)=\sum_{k=0}^{n-1}\frac{n}{n-k}=nH_n$, equivalently
\begin{equation}\label{eq:pdim-from-R}
\pdim_\ast(G)=nH_n-\mathsf C_n(\mathcal R_G^\ast)
=nH_n-\sum_{k=0}^{n-1}\frac{R_k^\ast(G)}{\binom{n-1}{k}}.
\end{equation}
Using $1/\binom{n-1}{k}=n\int_0^1t^k(1-t)^{n-1-k}\,dt$ and the substitution
$z=t/(1-t)$, the functional can also be written as an integral:
\[
\pdim_\ast(G)=n\int_0^\infty\frac{\mathcal N_G^\ast(z)}{(1+z)^{n+1}}\,dz .
\]
Thus $\pdim_\ast$ is a weighted coefficient functional of the resolving
polynomial, not merely a function of the number $\mathcal R_G^\ast(1)$ of
resolving sets. For instance, the two graphs of Example~\ref{ex:reversal}
below both have $44$ resolving sets, but their expectations are
$\frac{18}{5}$ and $\frac72$.

\subsection{Sampling without replacement}\label{subsec:wo}

If the landmarks are drawn uniformly \emph{without} replacement, let
$M_{\mathrm{wo}}^\ast$ be the first time the marked set is $\ast$-resolving,
and put $\pdimwo_\ast(G)=\E[M_{\mathrm{wo}}^\ast]$. The without-replacement
formula of~\cite[Theorem~1]{WildJansonWagnerLaurie2013} then reads as
follows.

\begin{proposition}\label{prop:wo}
$\displaystyle\pdimwo_\ast(G)=\sum_{k=0}^{n-1}\frac{N_k^\ast(G)}{\binom nk}
=\mathsf W_n(\mathcal N_G^\ast)$.
\end{proposition}

\begin{proof}
After $k$ draws the marked set is a uniform $k$-subset, and by
Proposition~\ref{prop:upward}, $M_{\mathrm{wo}}^\ast>k$ exactly when it is
non-resolving. Hence $\Prb(M_{\mathrm{wo}}^\ast>k)=N_k^\ast/\binom nk$, and
the tail-sum formula $\E[M_{\mathrm{wo}}^\ast]=\sum_{k\ge0}\Prb(M_{\mathrm{wo}}^\ast>k)$
gives the claim, the sum stopping at $k=n-1$ because $N_n^\ast=0$.
\end{proof}

The two models apply different positive weights to the same profile, and
they need not order graphs in the same way.

\begin{example}\label{ex:reversal}
Let $G$ and $H$ be the graphs on $\{0,1,\dots,5\}$ with edge sets
\[
E(G)=\{05,15,24,34,35\},
\qquad
E(H)=\{05,14,15,23,25,34,45\}.
\]
Their standard non-resolving profiles are
\[
N(G)=(1,6,8,4,1,0,0),
\qquad
N(H)=(1,6,10,3,0,0,0).
\]
Hence
\begin{align*}
\pdimwo(G)&=\tfrac{14}{5}<\tfrac{169}{60}=\pdimwo(H),\\
\pdim(G)&=\tfrac{18}{5}>\tfrac72=\pdim(H).
\end{align*}
So $G$ is faster to resolve without replacement and $H$ is faster with
replacement: the with-re\-placement weights $1/\binom{n-1}{k}$ favour the
profile of $H$, whose non-resolving sets are concentrated at small sizes.
\end{example}

Unless stated otherwise, we use sampling with replacement.

\subsection{Variance}\label{subsec:variance}

The profile also determines the second moment of $M^\ast$, through the
probabilistic decomposition of~\cite{WildJansonWagnerLaurie2013}. Let $U_k$
be the set of marked vertices at the moment when exactly $k$ distinct
vertices have appeared, and let $J^\ast=\min\{k:U_k\in\mathcal R_G^\ast\}$.
The order in which new vertices appear is a uniform random permutation of
$V(G)$, so $U_k$ is a uniform random $k$-subset and, by
Proposition~\ref{prop:upward},
\begin{equation}\label{eq:J-tail}
a_k^\ast:=\Prb(J^\ast>k)=\Prb(U_k\notin\mathcal R_G^\ast)=\frac{N_k^\ast}{\binom nk}.
\end{equation}
For $0\le k\le n-1$ let $T_k$ be the number of draws needed to go from $k$
to $k+1$ distinct marked vertices. It is geometric with success probability
$(n-k)/n$, and the waiting times $(T_k)$ are independent of the order of
appearance. Let $L_j=T_0+\dots+T_{j-1}$ be the number of draws needed to see
$j$ distinct vertices; then $M^\ast=L_{J^\ast}$ with $J^\ast$ independent of
$(T_k)$. We set $H_0=0$. With $1-q_k=a_k^\ast$, the variance formula
of~\cite[Remark~1]{WildJansonWagnerLaurie2013} gives the following.

\begin{proposition}\label{prop:variance}
\[
\E\bigl[(M^\ast)^2\bigr]
=\sum_{k=0}^{n-1}a_k^\ast\left(\frac{n(n+k)}{(n-k)^2}
+\frac{2n^2}{n-k}\bigl(H_n-H_{n-k}\bigr)\right),
\]
and $\Var(M^\ast)=\E\bigl[(M^\ast)^2\bigr]-\pdim_\ast(G)^2$.
\end{proposition}

Substituting the profiles computed in Section~\ref{sec:families} gives, for
instance, the following values for the standard notion (the edge notion has
the same profiles, hence the same variances, for these graphs).

\begin{corollary}\label{cor:variance-simple}
\begin{align*}
\Var(M(P_n))&=\frac{3(n-2)}{(n-1)^2}&&(n\ge3),\\
\Var(M(C_{2k+1}))&=\frac{2k+1}{4k^2}&&(k\ge1),\\
\Var(M(C_{2k}))&=\frac{k}{(k-1)^2}&&(k\ge2),\\
\Var(M(K_n))&=\sum_{i=1}^{n-2}\frac{ni}{(n-i)^2}&&(n\ge3).
\end{align*}
\end{corollary}

\begin{proof}
For $K_n$, $J=n-1$ almost surely (Section~\ref{subsec:complete}), so
$M=L_{n-1}$ is a sum of independent geometric variables and
$\Var(M)=\sum_{i=0}^{n-2}\Var(T_i)=\sum_{i=0}^{n-2}\frac{ni}{(n-i)^2}$. For
paths and cycles, insert the profiles of Propositions~\ref{prop:path}
and~\ref{prop:cycle-std} into Proposition~\ref{prop:variance}. For example,
for the odd cycle $a_0=a_1=1$ and $a_k=0$ for $k\ge2$, so $J=2$ almost surely
and $\Var(M)=\Var(T_1)=\frac{n}{(n-1)^2}=\frac{2k+1}{4k^2}$.
\end{proof}

\section{Graph families}\label{sec:families}

In this section we compute $\pdim$, $\pdim_e$, and $\pdim_m$ for several
families. In each case we determine the resolving sets and apply
Theorem~\ref{thm:closed} or read the process as a coupon collector. Both rest
on the chain of Section~\ref{subsec:chain}; the mixed cycle is the only case
we solve by lumping that chain directly. The standard resolving polynomials
of complete graphs, paths, cycles, and complete bipartite graphs also appear
in Salman, Chaudhry, and
Javaid~\cite[Examples~3.1--3.3 and~3.6]{SalmanChaudhryJavaid2014}, and
closed forms for the numbers of resolving sets of each size on paths, cycles,
complete graphs, hypercubes, and grids are asked for
in~\cite[Section~3.8, item~(1)]{Geneson2025Prompt}. For the
edge notion we use the following
reduction. Let $G'$ be the graph obtained from $G$ by subdividing every edge
$e$ once, with new vertex $m_e$. Distances between original vertices double
under subdivision (see,
e.g.,~\cite{YanYangYeh2007,GhalavandKlavzarTavakoliYero2023}), so for
$s,v\in V(G)$ and $e\in E(G)$,
\begin{equation}\label{eq:subdivision}
d_{G'}(s,v)=2d_G(s,v),
\qquad
d_{G'}(s,m_e)=2d_G(s,e)+1.
\end{equation}

\begin{lemma}\label{lem:subdivision}
A set $S\subseteq V(G)$ is edge resolving for $G$ if and only if it
distinguishes every pair of subdivision vertices $m_e,m_f$ in $G'$.
\end{lemma}

\begin{proof}
By~\eqref{eq:subdivision}, $d_{G'}(s,m_e)=d_{G'}(s,m_f)$ if and only if
$d_G(s,e)=d_G(s,f)$.
\end{proof}

\subsection{Paths}\label{subsec:path}

Let $V(P_n)=\{0,1,\dots,n-1\}$ in path order, so $d(i,j)=|i-j|$.
Worley obtained the standard and edge expectations for paths
in~\cite[Theorem~2.2 and Lemma~2.15]{worley2026probabilistic} and the mixed
expectation in~\cite[Theorem~2.27]{worley2026probabilistic}; the arguments below
recover them from the complete resolving-set profiles.

\begin{proposition}\label{prop:path}
For $n\ge3$, the standard and edge non-resolving profiles of $P_n$ are both
$\mathcal N_{P_n}(z)=\mathcal N^e_{P_n}(z)=1+(n-2)z$. Consequently
\[
\pdim(P_n)=\pdim_e(P_n)=\frac{2n-3}{n-1}.
\]
\end{proposition}

\begin{proof}
If $\{i,j\}$ with $i\ne j$ failed to distinguish vertices $a<b$, then
$|i-a|=|i-b|$ and $|j-a|=|j-b|$ would force $i=j=(a+b)/2$. So every
$2$-set resolves $P_n$, and hence so does every larger set. The singleton
$\{i\}$ resolves if and only if $i$ is an endpoint, since an interior $i$
has the two neighbours $i\pm1$ at distance $1$. This gives
$\mathcal N_{P_n}(z)=1+(n-2)z$.

For edges apply Lemma~\ref{lem:subdivision}: the subdivision $P_n'$ is the
path $P_{2n-1}$, the landmarks become the even positions $2i$, and the
subdivision vertices are the odd positions. By the first part, every pair of
landmarks and every endpoint landmark resolves $P_{2n-1}$. An interior
landmark $i$ does not edge-resolve $P_n$: both edges at $i$ have distance
$0$ to it. Hence $\mathcal N^e_{P_n}=\mathcal N_{P_n}$. Finally, by
Theorem~\ref{thm:closed},
$\pdim(P_n)=1+\frac{n}{n-1}\cdot\frac{n-2}{n}=\frac{2n-3}{n-1}$.
\end{proof}

\begin{proposition}\label{prop:path-mixed}
For $n\ge2$, a set is mixed resolving for $P_n$ if and only if it contains
both endpoints, so $\mathcal R^m_{P_n}(z)=z^2(1+z)^{n-2}$ and
\[
\pdim_m(P_n)=\frac{3n}{2}.
\]
\end{proposition}

\begin{proof}
The characterization is due to Kelenc, Kuziak, Taranenko, and Yero
\cite{KelencKuziakTaranenkoYero2017}; it is also the case $\ell=2$ of
Lemma~\ref{lem:tree-mixed-family} below. The process therefore stops when
both endpoints have been drawn, a coupon collector for $2$ of the $n$
coupons, so $\pdim_m(P_n)=nH_2=\frac{3n}{2}$.
\end{proof}

\subsection{Complete graphs}\label{subsec:complete}

Worley obtained the three expectations for complete
graphs~\cite[Theorem~2.4, Lemma~2.17, and Theorem~2.28]{worley2026probabilistic}.
We recover them simultaneously from their resolving-set profiles.

\begin{proposition}\label{prop:complete}
For $n\ge3$, a set is resolving (equivalently, edge resolving) for $K_n$ if
and only if it has at least $n-1$ vertices, and the only mixed resolving set
is $V(K_n)$. Consequently
\[
\pdim(K_n)=\pdim_e(K_n)=n(H_n-1),
\qquad
\pdim_m(K_n)=nH_n .
\]
\end{proposition}

\begin{proof}
If $u,v\notin S$, the transposition of $u$ and $v$ is an automorphism fixing
$S$ that moves $u$ and moves the edge $uw$ for any third vertex $w$, so by
Lemma~\ref{lem:automorphism} $S$ is neither resolving nor edge resolving.
By Lemma~\ref{lem:co-singleton}, every $(n-1)$-set is resolving and edge
resolving, but not mixed resolving, because in $K_n$ every neighbour of a
vertex is a maximal neighbour. So $N_k=N_k^e=\binom nk$ for $k\le n-2$,
$N_{n-1}=N_{n-1}^e=0$, and $N_k^m=\binom nk$ for all $k\le n-1$.
Theorem~\ref{thm:closed} gives
$\pdim(K_n)=\sum_{k=0}^{n-2}\frac{n}{n-k}=n(H_n-1)$ and
$\pdim_m(K_n)=\sum_{k=0}^{n-1}\frac{n}{n-k}=nH_n$.
\end{proof}

\subsection{Cycles}\label{subsec:cycle}

Let $V(C_n)=\Z_n$ with $i$ adjacent to $i\pm1$. For $s,x\in\Z_n$ the
distance $d(s,x)$ depends only on $\pm(x-s)$, so
\begin{equation}\label{eq:reflection}
d(s,x)=d(s,y)\iff y\in\{x,\,2s-x\}.
\end{equation}
Both $\dim(C_n)$ and $\edim(C_n)$ are known to equal
$2$~\cite{KelencTratnikYero2018}; the next proposition lists all
non-resolving sets. The corresponding standard and edge
expectations were obtained by Worley~\cite[Theorem~2.3 and
Lemma~2.16]{worley2026probabilistic}.

\begin{proposition}\label{prop:cycle-std}
Let $n\ge3$. For the standard and the edge notion alike, a set $S\subseteq
V(C_n)$ is non-resolving if and only if $|S|\le1$, or $n=2k$ is even and $S$
is an \emph{antipodal pair} $\{a,a+k\}$. Hence
\[
\mathcal N_{C_{2k+1}}(z)=1+(2k+1)z,
\qquad
\mathcal N_{C_{2k}}(z)=1+2kz+kz^2,
\]
and
\[
\pdim(C_n)=\pdim_e(C_n)=
\begin{cases}
\dfrac{2n-1}{n-1},& n\text{ odd},\\[8pt]
\dfrac{2n-2}{n-2},& n\text{ even}.
\end{cases}
\]
\end{proposition}

\begin{proof}
By~\eqref{eq:reflection}, $\{a\}$ does not distinguish $a+1$ from $a-1$. A
pair $\{a,b\}$ fails to distinguish some $x\ne y$ if and only if
$y=2a-x=2b-x$, that is, $2(a-b)\equiv0\pmod n$; this happens exactly when
$n$ is even and $b=a+n/2$, and then $x=a+1$, $y=a-1$ is such a pair. Every
set of three vertices contains a non-antipodal pair, so it resolves. For
edges, Lemma~\ref{lem:subdivision} replaces $C_n$ by $C_{2n}$, landmarks by
even positions $2a$, and edges by odd positions. By~\eqref{eq:reflection} in
$\Z_{2n}$, two odd positions $x\ne y$ are equidistant from $2a$ and $2b$ if
and only if $y=4a-x=4b-x$, i.e.\ $4(a-b)\equiv0\pmod{2n}$, which is the same
condition $2(a-b)\equiv0\pmod n$; and a single landmark $2a$ does not
distinguish $2a+1$ from $2a-1$. So the two profiles coincide.

For odd $n$, Theorem~\ref{thm:closed} gives $1+\frac{n}{n-1}=\frac{2n-1}{n-1}$.
For $n=2k$,
\[
\pdim(C_n)=1+\frac{n}{n-1}+\frac{n}{n-2}\cdot\frac{k}{\binom n2}
=1+\frac{n}{n-1}+\frac{n}{(n-1)(n-2)}=\frac{2n-2}{n-2}.
\qedhere
\]
\end{proof}

\subsubsection*{The mixed cycle}

For the mixed notion we use a criterion of Sedlar and \v{S}krekovski
\cite{SedlarSkrekovski2021Mixed}. Three distinct vertices $x,y,z$ of $C_n$
form a \emph{geodesic triple} if $d(x,y)+d(y,z)+d(z,x)=n$, i.e.\ the three
arcs they cut out each have length at most $n/2$. Specializing their
characterization of mixed resolving sets of unicyclic graphs to the cycle,
$S$ is mixed resolving if and only if it contains a geodesic triple. For
$S=\{a_1<\dots<a_m\}\subseteq\Z_n$ with $m\ge1$, the \emph{cyclic gaps} are
$g_i=a_{i+1}-a_i$ for $i<m$ and $g_m=n+a_1-a_m$, and the \emph{span} $r(S)$
is the number of vertices of a shortest arc containing $S$.

\begin{lemma}\label{lem:cycle-gap}
Let $n\ge3$ and $S\subseteq V(C_n)$. Then $S$ is mixed resolving if and only
if $|S|\ge3$ and every cyclic gap of $S$ is at most $\lfloor n/2\rfloor$.
Equivalently, a nonempty $S$ is mixed non-resolving if and only if $|S|\le2$
or $r(S)\le\lceil n/2\rceil$.
\end{lemma}

\begin{proof}
If some gap exceeds $\lfloor n/2\rfloor$, it exceeds $n/2$, and every triple
from $S$ has an arc containing that gap, so $S$ has no geodesic triple.
Conversely, let $|S|\ge3$ with all gaps at most $n/2$. Fix $x\in S$ and let
$y$ be the last vertex of $S$ at clockwise distance at most $n/2$ from $x$;
$y\ne x$ because the first gap after $x$ is at most $n/2$. If the next
vertex $y'$ of $S$ after $y$ differs from $x$, then the arcs $x\to y$,
$y\to y'$, and $y'\to x$ have lengths at most $n/2$, $\lfloor n/2\rfloor$,
and less than $n/2$, so $\{x,y,y'\}$ is a geodesic triple. Otherwise all of
$S$ lies on the clockwise arc from $x$ to $y$, whose length $n-g$ (with $g$
the gap from $y$ to $x$) is at most $n/2$ while $g\le n/2$; thus $n$ is
even, $y=x+n/2$, and any third vertex $z\in S$ gives the geodesic triple
$\{x,z,y\}$. For the second statement, the largest gap $g^\ast$ and the
span satisfy $r(S)=n-g^\ast+1$, so $g^\ast\ge\lfloor n/2\rfloor+1$ if and
only if $r(S)\le\lceil n/2\rceil$.
\end{proof}

In particular, for $n=2k+1$ a set is mixed non-resolving exactly when it lies
in an arc of $k+1$ consecutive vertices, and for $n=2k$ exactly when it lies
in an arc of $k$ consecutive vertices or is an antipodal pair.

\begin{theorem}\label{thm:cycle-mixed}
\begin{align*}
\pdim_m(C_{2k+1})&=5+\frac{1}{k(k+1)}&&(k\ge1),\\
\pdim_m(C_{2k})&=5+\frac{1}{k-1}-\frac{1}{2k-1}-\frac{4}{k+1}&&(k\ge2).
\end{align*}
In particular $\pdim_m(C_n)\to5$ as $n\to\infty$.
\end{theorem}

\begin{proof}
Let $\mathcal{A}$ be the set of mixed resolving sets of $C_n$, and for
$r\ge1$ let $B_r$ be the set of nonempty sets $S\notin\mathcal{A}$ with
$r(S)=r$. Together with $\{\varnothing\}$, these sets partition
$2^{V(C_n)}$. By Lemma~\ref{lem:cycle-gap}, a nonempty set not in
$\mathcal{A}$ has span at most $\lceil n/2\rceil$ or at most two vertices.
Hence for $n=2k+1$ the nonempty classes are $B_1,\dots,B_{k+1}$. For $n=2k$
they are $B_1,\dots,B_{k+1}$, and $B_{k+1}$ consists exactly of the
antipodal pairs: a set of span $k+1$ not in $\mathcal{A}$ has at most two
vertices, and a pair of span $k+1$ is at distance $k$. If
$r(S)\le\lceil n/2\rceil$, the largest gap $n-r(S)+1$ of $S$ exceeds $n/2$,
so the shortest arc containing $S$ is unique.

We lump the chain of Section~\ref{subsec:chain} along this partition. For
each class $B_r$ below we count, for $S\in B_r$, the vertices $v$ for which
$S\cup\{v\}$ lies in each class. These counts depend only on $r$, so by the
lumpability criterion of Kemeny and Snell~\cite[Theorem~6.3.2]{KemenySnell1960}
the class of the marked set is a Markov chain, and the expected remaining
time from $S\in B_r$ depends only on $r$; we denote it by $E_r$. The first
draw always produces a singleton, so $\pdim_m(C_n)=1+E_1$.

We first determine how adding one vertex changes the span. Let $S\in B_r$
with $r\le\lceil n/2\rceil$, let $v$ be a vertex outside its shortest arc, at
clockwise distance $d$ beyond the end of that arc ($1\le d\le n-r$), and put
$\sigma=\min(r+d,\,n+1-d)$. Adding $v$ splits the outer gap $n-r+1$ of $S$
into gaps $d$ and $n-r+1-d$, and keeps the internal gaps of $S$, each of
which is at most $r-1\le\lfloor n/2\rfloor$. Figure~\ref{fig:cycle-insert}
shows both cases below and the antipodal case on $C_{10}$.
The larger of the two new gaps is $\max(d,n-r+1-d)=n+1-\sigma$.

\emph{Case $\sigma\le\lceil n/2\rceil$.} The new gap $n+1-\sigma$ is at least
$\lfloor n/2\rfloor+1$, while the other gaps sum to $\sigma-1\le\lfloor
n/2\rfloor$. So it is the largest gap, and $S\cup\{v\}$ has span $\sigma$; in
particular $S\cup\{v\}\in B_\sigma$.

\emph{Case $\sigma>\lceil n/2\rceil$.} Now $n+1-\sigma\le\lfloor n/2\rfloor$,
so every gap of $S\cup\{v\}$ is at most $\lfloor n/2\rfloor$, and by
Lemma~\ref{lem:cycle-gap} the set $S\cup\{v\}$ lies in $\mathcal{A}$ whenever
it has at least three vertices. (An internal gap can be the largest gap of
$S\cup\{v\}$ only in this case.)

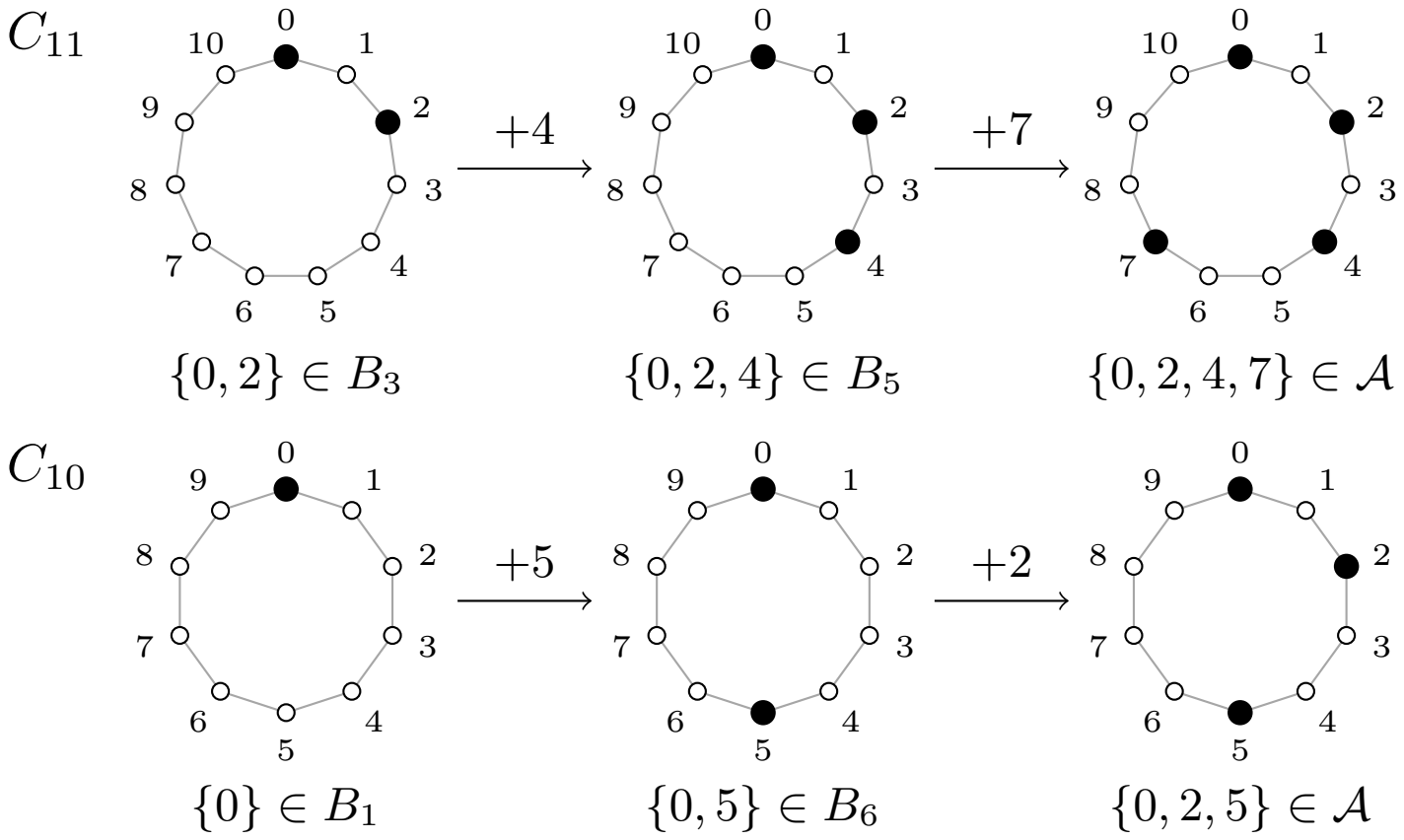
\begin{figure}[H]
\centering
\newcommand{\cycpanel}[4]{%
\begin{scope}[xshift=#1cm]
\foreach \i in {1,...,#2} {
  \pgfmathsetmacro{\j}{\i-1}
  \pgfmathsetmacro{\k}{mod(\i,#2)}
  \draw[gray!70] ({90-360*\j/#2}:0.75) -- ({90-360*\k/#2}:0.75);
}
\foreach \i in {1,...,#2} {
  \pgfmathtruncatemacro{\j}{\i-1}
  \draw[fill=white] ({90-360*\j/#2}:0.75) circle (1.6pt);
  \node[font=\tiny] at ({90-360*\j/#2}:1.0) {\j};
}
\foreach \s in {#3} \fill ({90-360*\s/#2}:0.75) circle (2.4pt);
\node[font=\footnotesize,anchor=north] at (0,-1.1) {#4};
\end{scope}}
\newcommand{\cycarrow}[2]{\draw[->] (#1+1.15,0) -- node[above,font=\footnotesize]{#2} (#1+2.05,0);}
\begin{tikzpicture}
\node[font=\small] at (-1.6,0.9) {$C_{11}$};
\cycpanel{0}{11}{0,2}{$\{0,2\}\in B_3$}
\cycarrow{0}{$+4$}
\cycpanel{3.2}{11}{0,2,4}{$\{0,2,4\}\in B_5$}
\cycarrow{3.2}{$+7$}
\cycpanel{6.4}{11}{0,2,4,7}{$\{0,2,4,7\}\in\mathcal{A}$}
\begin{scope}[yshift=-2.9cm]
\node[font=\small] at (-1.6,0.9) {$C_{10}$};
\cycpanel{0}{10}{0}{$\{0\}\in B_1$}
\cycarrow{0}{$+5$}
\cycpanel{3.2}{10}{0,5}{$\{0,5\}\in B_6$}
\cycarrow{3.2}{$+2$}
\cycpanel{6.4}{10}{0,2,5}{$\{0,2,5\}\in\mathcal{A}$}
\end{scope}
\end{tikzpicture}
\caption{On $C_{11}$, adding $4$ is the case $\sigma\le\lceil n/2\rceil$ and
adding $7$ the case $\sigma>\lceil n/2\rceil$. On $C_{10}$, adding the
antipode of a singleton gives an antipodal pair, and a third vertex gives a
set in $\mathcal{A}$. Filled vertices are landmarks.}
\label{fig:cycle-insert}
\end{figure}

\emph{Odd $n=2k+1$.} From $S\in B_r$, the $r$ vertices of the arc keep the
marked set in $B_r$; for each $s=r+1,\dots,k+1$ exactly two outside vertices
move it to $B_s$; the remaining $r-1$ vertices move it to $\mathcal{A}$.
Hence
\[
(n-r)E_r=n+2\sum_{s=r+1}^{k+1}E_s\qquad(1\le r\le k+1).
\]
For $r=k+1$ this gives $E_{k+1}=\frac{2k+1}{k}$. Subtracting consecutive
equations gives $(n-r)E_r=(n-r+1)E_{r+1}$, so
$E_r=\frac{2k+2-r}{k+1}\cdot\frac{2k+1}{k}$. Therefore
\[
\pdim_m(C_{2k+1})=1+E_1=1+\frac{(2k+1)^2}{k(k+1)}=5+\frac{1}{k(k+1)}.
\]

\emph{Even $n=2k$.} From $S\in B_r$ with $2\le r\le k$, the $r$ vertices of
the arc keep the marked set in $B_r$, two vertices move it to $B_s$ for each
$s=r+1,\dots,k$, and the remaining $r$ vertices move it to $\mathcal{A}$,
since the new set has at least three vertices. From $S\in B_{k+1}$, the two
marked vertices keep it in $B_{k+1}$ and every other vertex yields a mixed
resolving triple. From $S\in B_1$, one vertex keeps it in $B_1$, two
vertices move it to $B_s$ for each $s=2,\dots,k$, and the antipode moves it
to $B_{k+1}$. Thus
\begin{gather*}
(n-r)E_r=n+2\sum_{s=r+1}^{k}E_s\quad(2\le r\le k),
\qquad
E_{k+1}=\frac{k}{k-1},\\
(n-1)E_1=n+2\sum_{s=2}^{k}E_s+E_{k+1} .
\end{gather*}
As before, $E_k=2$ and $E_r=\frac{2(2k+1-r)}{k+1}$, so
$\sum_{s=2}^kE_s=\frac{3k(k-1)}{k+1}$ and
\[
E_1=\frac{1}{2k-1}\left(2k+\frac{6k(k-1)}{k+1}\right)+\frac{k}{(k-1)(2k-1)}
=\frac{4k}{k+1}+\frac{1}{k-1}-\frac{1}{2k-1}.
\]
Adding $1$ gives the stated formula.
\end{proof}

For example, $\pdim_m(C_3)=\frac{11}{2}=\pdim_m(K_3)$ and
$\pdim_m(C_4)=\frac{13}{3}$. Lemma~\ref{lem:cycle-gap} also gives the mixed
non-resolving profile of the cycle: $N_0^m(C_n)=1$, $N_1^m(C_n)=n$, and
$N_2^m(C_n)=\binom n2$, while
\begin{equation}\label{eq:cycle-mixed-profile}
N_k^m(C_n)=n\binom{\lfloor(n-1)/2\rfloor}{k-1}\qquad(k\ge3).
\end{equation}

\begin{remark}\label{rem:cycle-words}
Counting words gives both formulas of Theorem~\ref{thm:cycle-mixed} at once.
Let $n\ge3$ and $b=\lceil n/2\rceil$. By the tail-sum formula,
$\pdim_m(C_n)=\sum_{t\ge0}\Prb(M^m>t)$, and after $t$ draws the marked set
is the set of letters of a uniform word in $\Z_n^t$. By
Lemma~\ref{lem:cycle-gap}, a nonempty set is mixed non-resolving exactly
when it lies in an arc of $b$ consecutive vertices or, for even $n$, is an
antipodal pair; an antipodal pair has span $b+1$, so the two cases are
disjoint. For the first case, a word of length $t\ge1$ determines the first
vertex $a$ of such an arc that occurs in the word: two such vertices would
each lie within $b-1$ clockwise steps of the other, forcing $n\le2b-2$. For
each of the $n$ choices of $a$, the words using only the arc
$\{a,\dots,a+b-1\}$ and using $a$ number $b^t-(b-1)^t$. Each antipodal pair
is the letter set of $2^t-2$ words. Summing the geometric series,
\begin{align*}
\pdim_m(C_n)&=1+\sum_{t\ge1}\frac{n\bigl(b^t-(b-1)^t\bigr)}{n^t}
+\mathbf 1_{2\mid n}\sum_{t\ge1}\frac{\frac n2\,(2^t-2)}{n^t}\\
&=1+\frac{n^2}{(n-b)(n-b+1)}+\mathbf 1_{2\mid n}\,\frac{n}{(n-2)(n-1)} .
\end{align*}
For $n=2k+1$ this is $5+\frac1{k(k+1)}$, and for $n=2k$ it is
$5+\frac1{k-1}-\frac1{2k-1}-\frac4{k+1}$.
\end{remark}

\subsection{Complete bipartite and complete multipartite graphs}\label{subsec:multipartite}

Let $K_{a_1,\dots,a_r}$ be the complete $r$-partite graph with parts
$A_1,\dots,A_r$ of sizes $a_1,\dots,a_r$, and let $N=a_1+\dots+a_r$. Write
$e_j(a)$ for the $j$-th elementary symmetric polynomial of
$a_1,\dots,a_r$, with $e_0(a)=1$. Two vertices in the same part are at
distance $2$, and two vertices in different parts are adjacent.

When every part has at least two vertices, the metric dimension of these
graphs is $N-r$~\cite{SaputroEtAl2009}.
We need the stronger set-level characterization below in order to determine
the entire resolving profile.

\begin{theorem}\label{thm:multipartite}
Let $r\ge2$ and $a_i\ge2$ for all $i$. A set $S$ resolves $K_{a_1,\dots,a_r}$
if and only if $|S\cap A_i|\ge a_i-1$ for every $i$. Consequently
\begin{gather*}
\mathcal R(z)=\prod_{i=1}^r\bigl(a_iz^{a_i-1}+z^{a_i}\bigr)
=z^{N-r}\prod_{i=1}^r(a_i+z),\\
\pdim(K_{a_1,\dots,a_r})=NH_N-\sum_{j=1}^{r}\frac{e_j(a)}{\binom{N-1}{j-1}}.
\end{gather*}
\end{theorem}

\begin{proof}
If two vertices of a part are unmarked, swapping them is an automorphism
fixing $S$, so $S$ is not resolving by Lemma~\ref{lem:automorphism}; this
is the twin argument of Hernando, Mora, Pelayo, Seara, and
Wood~\cite[Corollary~2.4]{HernandoMoraPelayoSearaWood2010}.
Conversely, suppose each part has at most one unmarked vertex. Marked
vertices are identified by the zero in their code. Two unmarked vertices
$u\in A_i$ and $v\in A_j$ lie in different parts, and a marked $s\in A_i$
(which exists because $a_i\ge2$) has $d(s,u)=2\ne1=d(s,v)$. This proves the
characterization and the product formula. The coefficient of $z^{N-j}$ is
$e_j(a)$, so by~\eqref{eq:pdim-from-R},
$\pdim=NH_N-\sum_{j=1}^r e_j(a)/\binom{N-1}{N-j}$.
\end{proof}

Since $e_1(a)=N$, for two parts the formula reads
\[
\pdim(K_{a,b})=N(H_N-1)-\frac{ab}{N-1}\qquad(a,b\ge2),
\]
and, for example, $\pdim(K_{2,2,2})=\frac{11}{2}$.

For complete bipartite graphs the dimensions are known: Kelenc, Tratnik, and
Yero~\cite{KelencTratnikYero2018} showed $\edim(K_{a,b})=a+b-2$, and
Kelenc, Kuziak, Taranenko, and Yero~\cite{KelencKuziakTaranenkoYero2017}
showed $\mdim(K_{a,b})=a+b-2$ for $a,b\ge3$ and $\mdim(K_{2,b})=b+1$. Parts
(i) and (ii) below follow their arguments; the theorem identifies the full
families of resolving sets.

\begin{theorem}\label{thm:bipartite-edge-mixed}
Let $a,b\ge2$ and $N=a+b$.
\begin{enumerate}[label=\textup{(\roman*)}]
\item The edge resolving sets of $K_{a,b}$ are exactly its resolving sets.
Hence $\pdim_e(K_{a,b})=\pdim(K_{a,b})$.
\item If $a,b\ge3$, the mixed resolving sets of $K_{a,b}$ are exactly its
resolving sets. Hence $\pdim_m(K_{a,b})=\pdim(K_{a,b})$.
\item A set is mixed resolving for $K_{2,b}$ if and only if it omits at most
one vertex, so $\pdim_m(K_{2,b})=N(H_N-1)$.
\end{enumerate}
\end{theorem}

\begin{proof}
Write $L=A_1$ and $R=A_2$. As in Lemma~\ref{lem:co-singleton}, let $Z(x)$ be
the set of landmarks at distance $0$ from $x$.

(i) If two vertices $u,u'$ of one part are unmarked, swapping them fixes $S$
and moves the edge $uw$ for any $w$ in the other part, so $S$ is not edge
resolving. Conversely, suppose each part has at most one unmarked vertex.
An edge with two marked endpoints $p,q$ is the only edge with zero set
$\{p,q\}$. An edge with exactly one marked endpoint $p$ joins $p$ to the
unique unmarked vertex of the other part, so it is the only edge with zero
set $\{p\}$. At most one edge has no marked endpoint. So the zero sets
already distinguish all edges.

(ii) By~\eqref{eq:mixed-contained} it suffices to show that a set $S$
omitting at most one vertex $u\in L$ and at most one vertex $v\in R$ is mixed
resolving. Comparing zero sets as in~(i), the only pairs of elements with
equal zero sets are $\{p,pv\}$ for marked $p\in L$,
$\{q,qu\}$ for marked $q\in R$, and pairs among $u,v,uv$. A marked
$z\in L\setminus\{p\}$, which exists because $a\ge3$, has
$d(z,v)=1<2=d(z,p)$, so it distinguishes $p$ from $pv$; symmetrically for
$\{q,qu\}$. A marked $s\in L$ gives $d(s,u)=2$ and $d(s,v)=d(s,uv)=1$, and a
marked $s\in R$ gives $d(s,v)=2$ and $d(s,uv)=1$. So all pairs are
distinguished.

(iii) Let $L=\{x,y\}$. By Lemma~\ref{lem:co-singleton} a set omitting one
vertex $w$ is mixed resolving provided $w$ has no maximal neighbour, and this
holds: for $w\in R$ and a neighbour $y\in L$, the other vertex $x\in L$ lies
in $N[w]\setminus N[y]$; for $w\in L$ and a neighbour $v\in R$, any
$v'\in R\setminus\{v\}$ lies in $N[w]\setminus N[v]$. By Proposition~\ref{prop:upward} it remains to show that every set
omitting exactly two vertices is mixed non-resolving. If both omitted
vertices lie in the same part, swapping them is an automorphism fixing $S$.
If $S$ omits $x$ and $u\in R$, then the vertex $y$ and the edge $yu$ have
the same code: both are at distance $0$ from $y$, and every
$s\in R\setminus\{u\}$ has $d(s,y)=1=\min\{d(s,y),d(s,u)\}$. Hence
$N_k^m=\binom Nk$ for $k\le N-2$ and $N_{N-1}^m=0$, and
Theorem~\ref{thm:closed} gives $N(H_N-1)$.
\end{proof}

For $b=2$ this recovers $\pdim_m(K_{2,2})=\pdim_m(C_4)=\frac{13}{3}$.

For $r\ge3$ and all $a_i\ge2$, Peterin and
Yero~\cite[Corollary~2]{PeterinYero2020} obtained edge metric dimension
$N-1$. Hayat, Khan, and Zhong~\cite[Theorem~4]{HayatKhanZhong2022} stated
$N-r$ for the edge metric dimension; their Theorem~5 also gives $N-r$ for the
mixed metric dimension when all $a_i\ge3$. Theorem~\ref{thm:multipartite-edge-mixed}
below gives $N-1$ for both notions. For example, in $K_{3,3,5}$ the edge and
mixed metric dimensions are $10$, whereas the mixed example following
Theorem~5 of~\cite{HayatKhanZhong2022} gives $8$: if a set omits two
vertices $u,v$, choose $w$ in a part containing neither; then the edges $uw$
and $vw$ have the same code.

\begin{theorem}\label{thm:multipartite-edge-mixed}
Let $r\ge3$ and $a_i\ge2$ for all $i$. A set is edge resolving, and
equivalently mixed resolving, for $K_{a_1,\dots,a_r}$ if and only if it omits
at most one vertex. Consequently
\[
\pdim_e(K_{a_1,\dots,a_r})=\pdim_m(K_{a_1,\dots,a_r})=N(H_N-1).
\]
\end{theorem}

\begin{proof}
Let $w$ be a vertex and $v\in A_i$ a neighbour of $w$. Any $z\in
A_i\setminus\{v\}$ has $d(z,w)=1<2=d(z,v)$, so $v$ is not a maximal neighbour
of $w$, and by Lemma~\ref{lem:co-singleton} every set omitting one vertex is
mixed resolving. By Proposition~\ref{prop:upward} it suffices to show that a
set $S$ omitting exactly two vertices $u,v$ is not edge resolving. Because
$r\ge3$, some part $A_j$ contains neither $u$ nor $v$; pick $w\in A_j$, which
is marked. For every landmark $s$: if $s=w$ both edges $uw,vw$ are at
distance $0$; if $s\in A_j\setminus\{w\}$ then $d(s,w)=2$ and
$d(s,u)=d(s,v)=1$; otherwise $d(s,w)=1$ and $d(s,u),d(s,v)\ge1$. In all cases
$d(s,uw)=d(s,vw)$. Theorem~\ref{thm:closed} then gives $N(H_N-1)$.
\end{proof}

\subsection{Trees}\label{subsec:trees}

Let $T$ be a tree of order $n\ge3$ with $\ell$ leaves. A \emph{major vertex}
has degree at least $3$. A leaf $u$ is a \emph{terminal leaf} of a major
vertex $v$ if every internal vertex of the $u$--$v$ path has degree $2$; the
vertices of that path other than $v$ form a \emph{terminal branch} of $v$.
A major vertex with at least one terminal leaf is \emph{exterior}. We write
$\mathcal M$ for the set of exterior major vertices, $t_v$ for the number of
terminal branches of $v$, and $b_{v,1},\dots,b_{v,t_v}$ for their sizes.

By upward closure, Slater's characterization of minimal resolving sets, as
stated by Boutin~\cite[Theorem~2]{Boutin2009}, gives the following criterion.
For a tree that is not a path, that characterization says that the minimal
resolving sets are exactly the sets consisting of one vertex from each of
all but one terminal branches of every $v\in\mathcal M$.

\begin{lemma}\label{lem:tree-criterion}
Let $T$ be a tree that is not a path. Then $S\subseteq V(T)$ is resolving if
and only if, for every $v\in\mathcal M$, $S$ meets all but at most one
terminal branch of $v$.
\end{lemma}

\begin{proof}
By Proposition~\ref{prop:upward}, $S$ is resolving if and only if it contains
a minimal resolving set. If $S$ meets all but at most one terminal branch of
every $v\in\mathcal M$, choosing one vertex of $S$ in each of all but one
terminal branches of every $v$ gives such a set; conversely, a minimal
resolving set inside $S$ meets all but one terminal branch of every $v$.
\end{proof}

We next show that the standard and edge resolving families of a tree
coincide; Kelenc, Tratnik, and Yero~\cite{KelencTratnikYero2018} showed
$\edim(T)=\dim(T)$. The identity also follows from a branch-resolving result
of Chakraborty, Foucaud, and
Hakanen~\cite[Proposition~14]{ChakrabortyFoucaudHakanen2025}.

\begin{proposition}\label{prop:tree-edge}
For every tree $T$ of order $n\ge3$, the edge resolving sets of $T$ are
exactly its resolving sets. In particular $\pdim_e(T)=\pdim(T)$.
\end{proposition}

\begin{proof}
Every tree is connected and bipartite, so every resolving set of $T$ is an
edge resolving set by~\cite[Lemma~2.1]{KelencMasaToshiSkrekovskiYero2023}.
Conversely, let $S$ be an edge resolving set. For paths the conclusion follows
from Proposition~\ref{prop:path}. Otherwise, the lower-bound argument
of~\cite[Remark~3]{KelencTratnikYero2018} shows that $S$ meets all but at most
one terminal branch at every exterior major vertex: if it missed two such
branches at a vertex $v$, the two edges incident to $v$ in those branches
would have the same distance to every vertex of $S$. Hence
Lemma~\ref{lem:tree-criterion} shows that $S$ resolves $T$.
\end{proof}

Lemma~\ref{lem:tree-criterion} makes the resolving polynomial of a tree a
product of local factors. Let $c$ be the number of vertices of $T$ lying in
no terminal branch, and put $A_{v,i}(x)=(1+x)^{b_{v,i}}-1$, which counts the
nonempty subsets of a branch.

\begin{theorem}\label{thm:tree-std}
If $T$ is a tree that is not a path, then
\[
\mathcal R_T(x)=(1+x)^c\prod_{v\in\mathcal M}\left(\prod_{i=1}^{t_v}A_{v,i}(x)
+\sum_{j=1}^{t_v}\prod_{i\ne j}A_{v,i}(x)\right),
\]
and
\[
\pdim(T)=\pdim_e(T)=nH_n-\sum_{k=0}^{n-1}\frac{[x^k]\mathcal R_T(x)}{\binom{n-1}{k}}.
\]
\end{theorem}

\begin{proof}
Terminal branches of distinct exterior major vertices are disjoint. By
Lemma~\ref{lem:tree-criterion}, a resolving set is obtained by choosing, for
each $v\in\mathcal M$, either nonempty subsets of all its terminal branches
or nonempty subsets of all but one, and an arbitrary subset of the $c$
remaining vertices; the display counts these choices by size. The second
formula is~\eqref{eq:pdim-from-R} together with
Proposition~\ref{prop:tree-edge}.
\end{proof}

The same product appears in reliability form in Graia, Huang, and Zhou~\cite{GraiaHuangZhou2026}, who study the model of independent landmark failures proposed in~\cite[Section~3.1]{Geneson2025Prompt}. If every vertex is a landmark and each fails independently with probability $q\in(0,1)$, the surviving landmarks resolve $G$ with probability $q^n\mathcal R_G((1-q)/q)$. Substituting $q=1/(1+x)$ in their product for trees and multiplying by $(1+x)^n$ gives the first display of Theorem~\ref{thm:tree-std}.

Thus the standard and edge processes stop once every exterior major vertex
has all but at most one terminal branch marked. A vertex $v\in\mathcal M$
with $t_v=1$ contributes the factor $A_{v,1}+1=(1+x)^{b_{v,1}}$, reflecting
that its single terminal branch imposes no constraint.

For the mixed notion, the tree only matters through its leaves. The following
characterization follows from Corollary~3.5 and Theorem~4.3 of Kelenc, Kuziak,
Taranenko, and Yero~\cite{KelencKuziakTaranenkoYero2017}.

\begin{lemma}\label{lem:tree-mixed-family}
A set is mixed resolving for a tree $T$ if and only if it contains every
leaf.
\end{lemma}

\begin{proof}
Every leaf lies in every mixed resolving set~\cite[Corollary~3.5]{KelencKuziakTaranenkoYero2017},
and $\mdim(T)=\ell$~\cite[Theorem~4.3]{KelencKuziakTaranenkoYero2017}, so the
set of leaves is a mixed basis; every superset is mixed resolving by
Proposition~\ref{prop:upward}.
\end{proof}

\begin{theorem}\label{thm:tree-mixed}
For every tree $T$ of order $n\ge2$ with $\ell$ leaves,
$\pdim_m(T)=nH_\ell$.
\end{theorem}

\begin{proof}
By Lemma~\ref{lem:tree-mixed-family}, the mixed process stops exactly when
every leaf has been drawn. While $i$ leaves are unmarked, each draw marks a
new leaf with probability $i/n$, so the waiting time for the next one is
geometric with mean $n/i$. Summing over $i=\ell,\ell-1,\dots,1$ gives
$nH_\ell$.
\end{proof}

Proposition~\ref{prop:path-mixed} is the case $\ell=2$.

\subsubsection*{Stars and spiders}

A \emph{spider} $S_{k_1,\dots,k_\ell}$ ($\ell\ge3$, $k_i\ge1$) consists of a
centre joined to $\ell$ disjoint paths (legs) with $k_1,\dots,k_\ell$
vertices, so $n=1+K$ with $K=k_1+\dots+k_\ell$. If $k_1=\dots=k_\ell=k$, we call the spider \emph{balanced} and denote it by $S_{\ell,k}$. Worley obtained the standard
formulas for balanced spiders and stars and their edge
analogues~\cite[Theorem~2.5, Corollary~2.7, and
Lemmas~2.18--2.19]{worley2026probabilistic}. For the mixed case, the calculation in~\cite[Theorem~2.29]{worley2026probabilistic} gives the expected number of draws needed to hit every leg. For $k>1$ this differs from the expected number of draws needed to mark every leaf. If $v$ is a leaf with neighbour $u$, then only $v$ distinguishes $u$ from $uv$. For $k=1$ the two stopping times coincide, giving the formula for stars in~\cite[Corollary~2.30]{worley2026probabilistic}.

The centre is the only exterior major vertex of a spider, and the legs are
its terminal branches. By
Lemma~\ref{lem:tree-criterion} and Proposition~\ref{prop:tree-edge}, the
standard and edge processes stop as soon as $\ell-1$ distinct legs have been
hit. A draw hits leg $i$ with probability $k_i/n$, so while the legs
$i_1,\dots,i_t$ have been hit the waiting time for a new leg has mean
$n/(K-k_{i_1}-\dots-k_{i_t})$, and the legs are hit in the order
$i_1,i_2,\dots$ with probability
$\prod_s k_{i_s}/(K-k_{i_1}-\dots-k_{i_{s-1}})$. Together with
Theorem~\ref{thm:tree-mixed}, this gives the following formulas.

\begin{corollary}\label{cor:spider}
Let $\ell\ge3$.
\begin{enumerate}[label=\textup{(\roman*)}]
\item For the spider $S_{k_1,\dots,k_\ell}$,
\begin{align*}
\pdim(S_{k_1,\dots,k_\ell})&=\pdim_e(S_{k_1,\dots,k_\ell})\\
&=\sum_{t=0}^{\ell-2}\ \sum_{(i_1,\dots,i_t)}
\left(\prod_{s=1}^{t}\frac{k_{i_s}}{K-\sum_{r<s}k_{i_r}}\right)
\frac{n}{K-\sum_{s\le t}k_{i_s}},
\end{align*}
where the inner sum runs over ordered $t$-tuples of distinct legs; the
$t=0$ term is $n/K$. Moreover, $\pdim_m(S_{k_1,\dots,k_\ell})=nH_\ell$.
\item For the balanced spider $S_{\ell,k}$ with $\ell$ legs of $k$
vertices,
\begin{gather*}
\pdim(S_{\ell,k})=\pdim_e(S_{\ell,k})=\frac{\ell k+1}{k}\,(H_\ell-1),\\
\pdim_m(S_{\ell,k})=(\ell k+1)H_\ell .
\end{gather*}
\item For the star $K_{1,\ell}$,
\begin{gather*}
\pdim(K_{1,\ell})=\pdim_e(K_{1,\ell})=(\ell+1)(H_\ell-1),\\
\pdim_m(K_{1,\ell})=(\ell+1)H_\ell .
\end{gather*}
\end{enumerate}
\end{corollary}

\section{Disjoint unions}\label{sec:union}

The marking process makes sense for disconnected graphs as well. Distances
take values in $\N\cup\{\infty\}$, with $d(u,v)=\infty$ for $u$ and $v$ in
different components, and $d(s,uv)=\min\{d(s,u),d(s,v)\}$ as before. For a
notion $\ast$, let $X^\ast(G)$ be the set of elements to be distinguished:
$V(G)$, $E(G)$, or $V(G)\cup E(G)$. We call a component $C$
\emph{$\ast$-trivial} if $|X^\ast(C)|=1$; thus the $\ast$-trivial
components are the isolated vertices for the standard and mixed notions and
the $K_2$-components for the edge notion. A component with at least one
element to distinguish is resolved by the empty set exactly when it is
$\ast$-trivial. For the edge notion, an isolated vertex has no elements to
distinguish and imposes no condition.

\begin{lemma}\label{lem:union-blockwise}
Let $G$ have components $C_1,\dots,C_m$ and let $S\subseteq V(G)$. Then $S$
is $\ast$-resolving for $G$ if and only if
\begin{enumerate}[label=\textup{(\roman*)}]
\item $S\cap V(C_j)$ is $\ast$-resolving for $C_j$ for every $j$, and
\item at most one $\ast$-trivial component is disjoint from $S$.
\end{enumerate}
\end{lemma}

\begin{proof}
A landmark outside $C_j$ is at distance $\infty$ from every element of
$C_j$, so it distinguishes no pair inside $C_j$; this gives~(i). Two elements
of different components that both avoid $S$ have the all-$\infty$ code, so
(ii) is necessary; by~(i), a component avoiding $S$ has at most one element,
so it is $\ast$-trivial or has no elements at all. Conversely, if $x\in
X^\ast(C_i)$ and $y\in X^\ast(C_j)$ with $i\ne j$, then by~(i) and~(ii) one
of $C_i,C_j$ meets $S$, say at $s\in C_i$, and $d(s,x)<\infty=d(s,y)$.
\end{proof}

Salman, Chaudhry, and Javaid~\cite{SalmanChaudhryJavaid2014} stated a product
rule for the standard resolving polynomial of a disjoint union. Under the
present convention, in which the empty set resolves a component containing
one element to be distinguished, trivial components require the qualification
below. We also treat the edge and mixed notions.

\begin{proposition}\label{prop:union-product}
If at most one of $G_1,G_2$ has a $\ast$-trivial component, then
\[
\mathcal R^\ast_{G_1\sqcup G_2}(z)=\mathcal R^\ast_{G_1}(z)\,\mathcal R^\ast_{G_2}(z).
\]
If both have a $\ast$-trivial component, the identity fails.
\end{proposition}

\begin{proof}
Write $S=S_1\cup S_2$ with $S_i=S\cap V(G_i)$. Under the hypothesis, all
$\ast$-trivial components of $G_1\sqcup G_2$ lie in one $G_i$, so
Lemma~\ref{lem:union-blockwise}, applied to $G_1\sqcup G_2$, $G_1$, and
$G_2$, shows that $S$ is $\ast$-resolving if and only if each $S_i$ is.
Hence $R_j^\ast(G_1\sqcup G_2)=\sum_{a+b=j}R_a^\ast(G_1)R_b^\ast(G_2)$. If
$C\subseteq G_1$ and $C'\subseteq G_2$ are $\ast$-trivial, then
$S_1=V(G_1)\setminus V(C)$ and $S_2=V(G_2)\setminus V(C')$ are
$\ast$-resolving by Lemma~\ref{lem:union-blockwise}. The pair $(S_1,S_2)$ is counted by the product, but
$S_1\cup S_2$ leaves the elements of $C$ and $C'$ with the same code.
\end{proof}

When several $\ast$-trivial components are present, the lemma still
determines the polynomial: $k$ isolated vertices contribute the factor
$\mathcal R_{kK_1}(z)=kz^{k-1}+z^k$ instead of $(1+z)^k$ for the standard
notion, since all but at most one of them must be marked.

By Theorem~\ref{thm:closed} and~\eqref{eq:pdim-from-R}, the product formula
gives the probabilistic metric dimension of a union from the polynomials of
the parts.

\begin{corollary}\label{cor:union-pdim}
Under the hypothesis of Proposition~\ref{prop:union-product}, with
$n=|V(G_1)|+|V(G_2)|$,
\[
\pdim_\ast(G_1\sqcup G_2)=nH_n-\mathsf C_n\bigl(\mathcal R^\ast_{G_1}\mathcal R^\ast_{G_2}\bigr).
\]
\end{corollary}

The values $\pdim_\ast(G_1)$ and $\pdim_\ast(G_2)$ alone do not determine
$\pdim_\ast(G_1\sqcup G_2)$.

\begin{example}\label{ex:union-counterexample}
On vertex set $\{0,\dots,5\}$, let $G_1$ have edge set
$\{01,12,23,04,05\}$ and let $G_2$ have edge set
$\{04,05,13,15,23,24,35,45\}$. Then
\[
\mathcal R_{G_1}(z)=7z^2+16z^3+14z^4+6z^5+z^6,
\qquad
\mathcal R_{G_2}(z)=3z^2+18z^3+15z^4+6z^5+z^6,
\]
and $\pdim(G_1)=\pdim(G_2)=\frac{18}{5}$. With $\mathcal R_{P_3}(z)=2z+3z^2+z^3$,
Corollary~\ref{cor:union-pdim} gives
\[
\pdim(G_1\sqcup P_3)=\frac{1011}{140}\approx7.221,
\qquad
\pdim(G_2\sqcup P_3)=\frac{1989}{280}\approx7.104 .
\]
The same happens for the other two notions. Each row below gives the edge
set of a graph $G$ on $\{0,\dots,5\}$, its expectation, and the expectation
after adjoining $P_3$.
\begin{center}
\renewcommand{\arraystretch}{1.4}
\begin{tabular}{@{}cccc@{}}
\toprule
$\ast$ & $E(G)$ & $\pdim_\ast(G)$ & $\pdim_\ast(G\sqcup P_3)$\\
\midrule
$e$ & $\{02,12,13,14,24,35\}$ & $\frac{39}{10}$ & $\frac{2109}{280}$\\
$e$ & $\{02,13,24,25,34,35\}$ & $\frac{39}{10}$ & $\frac{2103}{280}$\\
$m$ & $\{02,03,04,12,13,35\}$ & $\frac{19}{2}$ & $\frac{381}{20}$\\
$m$ & $\{01,03,04,05,12,23,25,34\}$ & $\frac{19}{2}$ & $\frac{747}{40}$\\
\bottomrule
\end{tabular}
\end{center}
\end{example}

Suppose that at most one of $G_1$ and $G_2$ has a $\ast$-trivial component. Then the orders and probabilistic metric dimensions of the two graphs determine the probabilistic metric dimension of their disjoint union up to a factor of $2$. Indeed, letting $n_i=|V(G_i)|$, $n=n_1+n_2$, and $L=\max_i\frac{n}{n_i}\pdim_\ast(G_i)$, Theorem~\ref{thm:union-bounds} gives $L\le\pdim_\ast(G_1\sqcup G_2)\le2L$.

The orders cannot be omitted in general. For example, let $tK_1$ denote the graph consisting of $t$ isolated vertices. For every $t\ge3$, we have $\pdim_e(P_3)=\frac32$ and $\pdim_e(tK_1)=0$, while $\pdim_e(P_3\sqcup tK_1)=\frac{t+3}{2}$, since the two edges are first distinguished when we draw either endpoint of $P_3$.

\begin{theorem}\label{thm:union-bounds}
Let $G_1,G_2$ have orders $n_1,n_2$, at most one of them with a $\ast$-trivial
component, and let $n=n_1+n_2$. Then
\[
\max_{i\in\{1,2\}}\frac{n}{n_i}\pdim_\ast(G_i)
\le\pdim_\ast(G_1\sqcup G_2)
\le\frac{n}{n_1}\pdim_\ast(G_1)+\frac{n}{n_2}\pdim_\ast(G_2).
\]
Both inequalities are strict if the empty set $\ast$-resolves neither $G_1$
nor $G_2$. If $G_2\cong K_1$, then
$\pdim_\ast(G_1\sqcup K_1)=\frac{n_1+1}{n_1}\pdim_\ast(G_1)$.
\end{theorem}

\begin{proof}
Realize the process on $G_1\sqcup G_2$ in two independent layers: i.i.d.\
labels $L_1,L_2,\dots$ with $\Prb(L_t=i)=n_i/n$ saying which part the $t$-th
draw lands in, and, independently, i.i.d.\ uniform vertex sequences of
$V(G_1)$ and $V(G_2)$, consumed in order by the draws with the corresponding
label. Let $M_i$ be the global draw index at which $G_i$ first resolves,
that is, the first time the marked vertices in $V(G_i)$ form a
$\ast$-resolving set of $G_i$, and let $K_i$ be the number of draws from
$V(G_i)$ up to that index. By the proof of
Proposition~\ref{prop:union-product} and upward closure, the resolution time
of $G_1\sqcup G_2$ is $M=\max(M_1,M_2)$. The count $K_i$ has the law of the
resolution time on $G_i$, so
$\E[K_i]=\pdim_\ast(G_i)$. The gaps between consecutive part-$i$ draws are
i.i.d.\ geometric with mean $n/n_i$ and independent of the part-$i$ vertex
sequence, for which $K_i$ is a stopping time. By Wald's identity,
$\E[M_i]=\frac{n}{n_i}\pdim_\ast(G_i)$. The bounds follow from
$M_i\le\max(M_1,M_2)\le M_1+M_2$.

If $\varnothing$ resolves neither part, then $\min(M_1,M_2)\ge1$, so
$\E[M]=\E[M_1]+\E[M_2]-\E[\min(M_1,M_2)]$ is strictly below the upper bound.
For the lower bound, let $i$ attain the maximum and $j\ne i$. With positive
probability the first $n_i$ draws are the vertices of $G_i$ in some order;
then $M_i\le n_i<M_j$, so $\E[M]-\E[M_i]=\E[(M_j-M_i)^+]>0$. Finally, if
$G_2\cong K_1$ then $M_2=0$ and $M=M_1$.
\end{proof}

The lower bound is nearly attained in the first example below; in the
second, the exact value is $\frac32$ times the lower bound. For
$P_6\sqcup K_6$ the value $\frac{13459}{770}\approx17.48$ is within half a
percent of the lower bound $2\pdim(K_6)=\frac{87}{5}$, while for
$P_3\sqcup P_3$ the value is $\frac92$ and the lower bound is
$2\pdim(P_3)=3$.

For sampling without replacement, the same argument with a uniform random
permutation gives the analogous bounds, with the weights
$\frac{n+1}{n_i+1}$ in place of $\frac{n}{n_i}$.

\section{Extremal results}\label{sec:extremal}

Classically, $1\le\dim(G)\le n-1$ for connected graphs of order $n\ge2$, with
equality exactly for $P_n$ and $K_n$. We prove the probabilistic analogue
directly from Theorem~\ref{thm:closed}, by comparing non-resolving profiles.
The standard notion reproduces the classical picture. For $n\ge4$, both $K_n$ and $K_n$ minus an edge maximize $\pdim_e$ and $\pdim_m$, while $\pdim_m(C_n)<\pdim_m(P_n)$.

The three upper bounds obtained by comparison with the complete graph were
established by Worley~\cite[Theorems~2.9, 2.21, and
2.31]{worley2026probabilistic}. We determine their equality cases and, for the
standard and edge notions, the corresponding lower extremum.

\begin{lemma}\label{lem:monotone}
Let $G$ and $H$ have order $n$, and let $\ast,\diamond$ be two of the
notions. If $N_k^\ast(G)\le N_k^\diamond(H)$ for all $0\le k\le n-1$, then
$\pdim_\ast(G)\le\pdim_\diamond(H)$, with strict inequality if one of the
inequalities is strict. The same holds for $\pdimwo$.
\end{lemma}

\begin{proof}
All coefficients in Theorem~\ref{thm:closed} and
Proposition~\ref{prop:wo} are positive.
\end{proof}

\subsection{The standard notion}

\begin{theorem}\label{thm:extremal-std}
For every connected graph $G$ of order $n\ge2$,
\[
\frac{2n-3}{n-1}=\pdim(P_n)\le\pdim(G)\le\pdim(K_n)=n(H_n-1),
\]
with equality on the left if and only if $G\cong P_n$ and on the right if
and only if $G\cong K_n$.
\end{theorem}

\begin{proof}
By Lemma~\ref{lem:co-singleton}, $N_{n-1}(G)=0$, and trivially
$N_k(G)\le\binom nk$; by Proposition~\ref{prop:complete} (and directly for
$n=2$), this is the profile of $K_n$. Equality forces
$N_{n-2}(G)=\binom n2$, i.e.\ $\dim(G)=n-1$, i.e.\ $G\cong K_n$. For the
lower bound, $N_0(G)=1$, and $N_1(G)\ge n-2$ because a graph with a
resolving singleton is a path, which has exactly two. So $N_k(G)\ge
N_k(P_n)$ for all $k$ by Proposition~\ref{prop:path}, and equality forces
$\dim(G)=1$, i.e.\ $G\cong P_n$. Lemma~\ref{lem:monotone} completes the
proof.
\end{proof}

The same argument shows that
$\pdimwo(P_n)\le\pdimwo(G)\le\pdimwo(K_n)$, with the same equality cases.
Summing the coefficient comparisons in the proof also gives
\[
n+1=\mathcal R_{K_n}(1)\le\mathcal R_G(1)\le\mathcal R_{P_n}(1)=2^n-n+1,
\]
again with the same equality cases. This answers the fixed-order case of the
question in~\cite[Section~3.8, item~(7)]{Geneson2025Prompt} on graphs with the
fewest and the most resolving sets, for connected graphs.

\subsection{The edge notion}

\begin{proposition}\label{prop:extremal-edge}
For every connected graph $G$ of order $n\ge3$,
\[
\pdim_e(P_n)\le\pdim_e(G)\le\pdim_e(K_n)=n(H_n-1).
\]
The lower bound is attained only by $P_n$. The upper bound is attained if and
only if $\edim(G)=n-1$.
\end{proposition}

\begin{proof}
The argument of Theorem~\ref{thm:extremal-std} applies verbatim, using that
$V(G)\setminus\{w\}$ is edge resolving (Lemma~\ref{lem:co-singleton}), that
$\edim(G)=1$ if and only if $G$ is a path \cite{KelencTratnikYero2018}, and
that $P_n$ has two edge resolving singletons (Proposition~\ref{prop:path}).
Equality in the upper bound means that no $(n-2)$-set is edge resolving,
i.e.\ $\edim(G)=n-1$.
\end{proof}

Zubrilina~\cite[Theorem~2.2]{Zubrilina2018} characterized these graphs:
$\edim(G)=n-1$ if and only if every two distinct vertices $v_1,v_2$ have a
common neighbour $u$ that is adjacent to every vertex adjacent to exactly one
of $v_1,v_2$. For every $n\ge4$ the upper bound is therefore attained by
graphs other than $K_n$, for example the complete multipartite graphs of
Theorem~\ref{thm:multipartite-edge-mixed} and $K_n$ minus an edge. For the
latter we give a direct argument. Let $G=K_n-uv$ with $n\ge4$, and let $S$
omit two vertices $x,y$. We find a
marked $w$ adjacent to $x$ and $y$ such that the edges $xw$ and $yw$ have the
same code. For a landmark $s$ we have $d(s,xw)=d(s,yw)=1$ whenever
$d(s,w)=1$ and $s\ne w$, and $d(s,w)=2$ only if $\{s,w\}=\{u,v\}$. If
$\{u,v\}\cap\{x,y\}\ne\varnothing$, choose $w\notin\{u,v,x,y\}$, which is
possible because $n\ge4$ and $|\{u,v,x,y\}|\le3$; then $d(s,w)\le1$ for all
landmarks. Otherwise choose $w=u$; the only landmark at distance $2$ from
$w$ is $v$, and $d(v,x)=d(v,y)=1$. In both cases $xw$ and $yw$ have the same
code, so $\edim(K_n-uv)=n-1$.

\subsection{The mixed notion}

\begin{proposition}\label{prop:extremal-mixed-max}
For every connected graph $G$ of order $n$, $\pdim_m(G)\le nH_n$, with
equality if and only if $\mdim(G)=n$, that is, if and only if every vertex of
$G$ has a maximal neighbour. In particular, every graph with at least two
universal vertices (vertices adjacent to every other vertex) attains the
maximum, for example $K_n$ and $K_n$ minus an edge ($n\ge4$).
\end{proposition}

\begin{proof}
Each term of Theorem~\ref{thm:closed} is at most $\frac{n}{n-k}$, and the sum
of these is $nH_n$; equality holds exactly when $N_k^m=\binom nk$ for all
$k\le n-1$, i.e.\ when no $(n-1)$-set is mixed resolving. By
Lemma~\ref{lem:co-singleton} this means that every vertex has a maximal
neighbour, which recovers the characterization of $\mdim(G)=n$ in
\cite{KelencKuziakTaranenkoYero2017}. If $G$ has two universal vertices,
every vertex has a universal neighbour, and a universal neighbour is
maximal.
\end{proof}

For the lower bound, the path is extremal at the lowest levels of the
profile but not overall.

\begin{proposition}\label{prop:mixed-low-levels}
For every connected graph $G$ of order $n\ge2$,
$N_0^m(G)=1$, $N_1^m(G)=n$, and $N_2^m(G)\ge\binom n2-1=N_2^m(P_n)$.
\end{proposition}

\begin{proof}
A vertex $v$ and an incident edge are both at distance $0$ from $v$, so no
singleton is mixed resolving. Since $\mdim(G)=2$ only for paths
\cite{KelencKuziakTaranenkoYero2017}, and $P_n$ has exactly one mixed
resolving pair by Proposition~\ref{prop:path-mixed}, $G$ has at most one mixed
resolving pair.
\end{proof}

\begin{example}\label{ex:c4-p4}
The profiles of $P_4$ and $C_4$ are $N^m(P_4)=(1,4,5,2,0)$ and
$N^m(C_4)=(1,4,6,0,0)$, so
\[
\pdim_m(C_4)=\frac{13}{3}<6=\pdim_m(P_4).
\]
The path has fewer non-resolving $2$-sets, while the cycle has fewer
non-resolving $3$-sets, which receive larger weight in
Theorem~\ref{thm:closed}. More generally, $\pdim_m(C_n)\le\frac{11}{2}$ for all $n\ge3$ by
Theorem~\ref{thm:cycle-mixed}, while $\pdim_m(P_n)=\frac{3n}{2}$ grows
linearly, so the path is far from minimal for every $n\ge4$.
\end{example}

We return to the mixed minimum in Section~\ref{sec:open}.

\subsection{Trees}

Worley~\cite[Theorems~2.10, 2.22, and~2.32]{worley2026probabilistic}
established the three upper bounds below. We determine their equality cases
using the non-resolving profiles and the formulas of
Section~\ref{subsec:trees}.

\begin{theorem}\label{thm:tree-extremal}
Let $T$ be a tree of order $n\ge3$. Then
\[
\frac{3n}{2}=\pdim_m(P_n)\le\pdim_m(T)\le\pdim_m(K_{1,n-1})=nH_{n-1},
\]
and, for $\ast$ standard or edge,
\[
\pdim_\ast(P_n)\le\pdim_\ast(T)\le\pdim_\ast(K_{1,n-1})=n(H_{n-1}-1).
\]
In each case equality holds on the left only for $P_n$ and on the right only
for $K_{1,n-1}$.
\end{theorem}

\begin{proof}
The mixed statement follows from Theorem~\ref{thm:tree-mixed}, because
$2\le\ell\le n-1$ with $\ell=2$ only for paths and $\ell=n-1$ only for
stars. For the standard notion the lower bound is
Theorem~\ref{thm:extremal-std}. For the upper bound, the profile of the star is
$N_k=\binom nk$ for $k\le n-3$, $N_{n-2}=\binom n2-(n-1)$, and $N_{n-1}=0$,
because a set resolves $K_{1,n-1}$ if and only if it contains at least $n-2$
leaves. Every tree has $N_{n-1}(T)=0$ and $N_k(T)\le\binom nk$, so by
Lemma~\ref{lem:monotone} it suffices to show that at most $\binom{n-1}2$ sets
$V\setminus\{a,b\}$ fail to resolve $T$, with equality only for the star. For
$n=3$ the only tree is $P_3\cong K_{1,2}$. For a path with $n\ge4$, no such
set fails, since it has at least two vertices (Proposition~\ref{prop:path}).
Otherwise, $V\setminus\{a,b\}$ misses a terminal branch exactly when the
branch is contained in $\{a,b\}$, so by Lemma~\ref{lem:tree-criterion} it
fails exactly when $\{a\}$ and $\{b\}$ are two terminal branches of size $1$
at the same exterior major vertex. If $v$ has $s_v$ terminal branches of size
$1$, the number of failing pairs is
\[
\sum_{v\in\mathcal M}\binom{s_v}{2}\le\binom{\sum_v s_v}{2}\le\binom{\ell}{2}
\le\binom{n-1}{2},
\]
and equality forces $\ell=n-1$, i.e.\ $T$ is a star. The edge notion follows
by Proposition~\ref{prop:tree-edge}.
\end{proof}

\section{Computational complexity}\label{sec:complexity}

Computing the metric dimension is
NP-hard~\cite{KhullerRaghavachariRosenfeld1996}. The expectation
$\pdim_\ast$ depends on the whole resolving family. Theorem~\ref{thm:closed}
expresses it as a weighted sum of the non-resolving coefficients $N_k^\ast(G)$,
and~\eqref{eq:pdim-from-R} makes it an affine function of the coefficients
of the resolving polynomial $\mathcal R_G^\ast(z)$. Two other natural
quantities come from the same polynomial: its coefficients $R_k^\ast(G)$,
the numbers of resolving sets of each size $k$, and its value
$\mathcal R_G^\ast(1)$, the number of all $\ast$-resolving sets. The
complexity of computing the total and the fixed-size counts is asked
in~\cite[Section~3.8]{Geneson2025Prompt}, in item~(2) for resolving sets and
in item~(5) for edge, mixed, and other variants.

A graph with $n\ge1$ vertices is given by its adjacency matrix, written row
by row as a binary string of length $n^2$, and a pair $(G,k)$ by the string
$1^k0$ followed by the adjacency matrix of $G$. Writing $k$ in binary
instead gives an equivalent problem, since $R_k^\ast(G)=0$ for $k>n$.

For the three \#P-completeness statements on general inputs in Theorem~\ref{thm:sharp-p}, the Lean~4 formalization~\cite{Lu2026LeanPDim} takes as input a list of Boolean rows in CSLib's list encoding. The rows represent vertices, and distinct vertices $u$ and $v$ are adjacent if entry $(u,v)$ or entry $(v,u)$ is $1$, with missing entries treated as $0$. For part~\textup{(ii)}, the input also includes $k$ in unary. For graphs with at least one vertex, the two encodings can be converted into each other in polynomial time. The formalization also accepts the empty table, which we exclude.

Disconnected graphs are
allowed, with the infinite distances of Section~\ref{sec:union}. The proof of
Theorem~\ref{thm:closed} uses only Proposition~\ref{prop:upward} and the fact
that $V(G)$ is $\ast$-resolving, and both hold for disconnected graphs. Since
$n\big/\bigl((n-k)\binom nk\bigr)=k!\,(n-1-k)!/(n-1)!$, the rational number
$\pdim_\ast(G)$ becomes an integer after scaling.
\begin{equation}\label{eq:scaled-pdim}
f_\ast(G):=(n-1)!\,\pdim_\ast(G)=\sum_{k=0}^{n-1}k!\,(n-1-k)!\,N_k^\ast(G).
\end{equation}
Each function below is set to $0$ on strings that do not encode its input. A
function $f$ from binary strings to $\N$ lies in \#P~\cite{Valiant1979} if
there are a polynomial $p$ and a polynomial-time predicate $\varphi$ such
that $f(x)$ is the number of strings $w$ of length $p(|x|)$ with
$\varphi(x,w)$. A function is \emph{\#P-hard} if every function in \#P can
be computed in polynomial time with an oracle for it, and \emph{\#P-complete}
if moreover it lies in \#P.

\begin{theorem}\label{thm:sharp-p}
For each notion $\ast$, the following functions are \#P-complete under
polynomial-time Turing reductions. For hardness, it suffices to query
connected graphs.
\begin{enumerate}[label=\textup{(\roman*)}]
\item the scaled expectation $G\mapsto f_\ast(G)$;
\item the coefficients $(G,k)\mapsto R_k^\ast(G)$ of the resolving
polynomial, with $k$ part of the input;
\item the number $G\mapsto\mathcal R_G^\ast(1)$ of $\ast$-resolving sets.
\end{enumerate}
Part~\textup{(ii)} is \#P-hard already on inputs $(G,k)$ for which $k$ is
the minimum size of an $\ast$-resolving set of $G$. In particular, if
$\pdim_\ast$ can be computed exactly in polynomial time, then so can
every function in \#P.
\end{theorem}

Proposition~\ref{prop:sharp-p-member} establishes membership in \#P.
For hardness, we reduce from counting vertex covers. The shared gadget
separates the leaf requirement from one test for each copy of a source edge
(Proposition~\ref{prop:unified-resolving}). A test is met by choosing a
source endpoint or one of its own two test vertices. For \textup{(iii)},
repeating the tests makes the normalized contribution of non-covers less
than one, so taking the integer part recovers the cover count. For
\textup{(ii)}, private pendants give a known minimum cover size, and two
tests per edge force the choice vertices of a minimum resolving set
to form a cover. For \textup{(i)}, varying the number of spare centres
lets us recover the total resolving-set count on the gadget from
expectation queries, then apply the same division and floor as in
\textup{(iii)}.

\begin{remark}\label{rem:non-resolving}
The identities $N_k^\ast(G)=\binom nk-R_k^\ast(G)$ and
$\sum_{k=0}^n N_k^\ast(G)=2^n-\mathcal R_G^\ast(1)$ transfer hardness to the
fixed-size and total non-resolving counts. The same verifier gives
membership in \#P by accepting non-resolving sets. The whole
non-resolving profile is \#P-hard because it supplies any fixed-size count.
\end{remark}

\begin{proposition}\label{prop:sharp-p-member}
For each notion $\ast$, the three functions of Theorem~\ref{thm:sharp-p} lie
in \#P.
\end{proposition}

\begin{proof}
Number the vertices $1,\dots,n$ by their rows in the adjacency matrix.
Since $V(G)$ is $\ast$-resolving, a non-resolving set $S$ misses some
vertex. Let $u_S$ be the largest-numbered vertex outside $S$. By
\eqref{eq:scaled-pdim}, $f_\ast(G)$ is the number of pairs $(S,\pi)$ in
which $S$ is $\ast$ non-resolving and $\pi$ is an ordering of $V(G)$ that
lists the vertices of $S$ first and ends with $u_S$. For each $S$ there are
$|S|!\,(n-1-|S|)!$ such orderings. The vertices of $S$ can come in any
order, and so can the other $n-1-|S|$ vertices outside $S$. Similarly,
$R_k^\ast(G)$ counts the resolving sets $S$ with $|S|=k$, and
$\mathcal R_G^\ast(1)$ counts all
resolving sets $S$. The verifier rejects every witness if the input does not
encode its intended object. Otherwise, for an input of length $L$, so that
$L\ge n^2$, it accepts only witnesses of length $2L$ that consist of the
$n$-bit indicator vector of a
set $S$, then, for $f_\ast$ only, the numbers of the vertices of an ordering
$\pi$ in order, each written with $n$ bits, and then zeros. Since
$n+n^2\le2L$, each set $S$, or each pair $(S,\pi)$, has exactly one witness.
The verifier checks the size of $S$ or the form of $\pi$, computes all
distances by breadth-first search (with value $\infty$ between components),
and decides whether $S$ is resolving by comparing the codes of all elements
to be distinguished. It runs in polynomial time.
\end{proof}

\subsection{The source problem}

The input to the source problem is a finite simple graph $J=(X,F)$,
where $X$ is its vertex set and $F$ is its edge set. A vertex cover is
a subset of $X$ that meets every edge of $F$. Write $\operatorname{VC}(J)$
for the number of such covers. Provan and Ball proved that computing
$\operatorname{VC}(J)$ is \#P-complete even for bipartite
graphs~\cite{ProvanBall1983}. We may assume $X\ne\varnothing$ since the
empty graph has one cover.

\subsection{The shared gadget}

In the query graph $G_{r,j}(J)$, the leaves let a resolving set read the
distance from each centre to every vertex or edge that contains no leaf.
The anchors distinguish the choice vertices. The shields restrict the
distinguishing vertices for a test pair to the pair itself and its two
source endpoints. Two fixed spare centres help identify the connector and its
incident edges. The $j$ additional spare centres let us vary the leaf
requirement while keeping the tests fixed.

\begin{figure}[!htb]
\centering
\begin{tikzpicture}[
  vertex/.style={circle,draw,fill=white,inner sep=1.6pt},
  centre/.style={rectangle,draw,fill=black!15,inner sep=2.5pt}]
  \node[vertex,label=above:{$o$}] (connector) at (0,1.35) {};
  \foreach \branch/\x in {fixeda/-2.6,fixedb/-1.0,extra/1.25} {
    \node[centre] (\branch) at (\x,0.4) {};
    \node[vertex] (\branch-left) at ({\x-0.4},-0.3) {};
    \node[vertex] (\branch-right) at ({\x+0.4},-0.3) {};
    \draw (connector)--(\branch) (\branch)--(\branch-left)
          (\branch)--(\branch-right);
  }
  \draw[dashed] (connector)--(2.8,1.35)
    node[right,font=\small] {to other centres};
  \node[font=\small] at (-1.8,-0.72) {Two fixed branches};
  \node[font=\small] at (1.25,-0.72) {Repeat $j$ times};
\end{tikzpicture}
\caption{The spare centres of $G_{r,j}(J)$. Each branch consists of a
centre joined directly to $o$ and two leaves of its own. The two fixed
branches ensure that a spare centre distinct from any given centre is
available.}
\label{fig:unified-spares}
\end{figure}
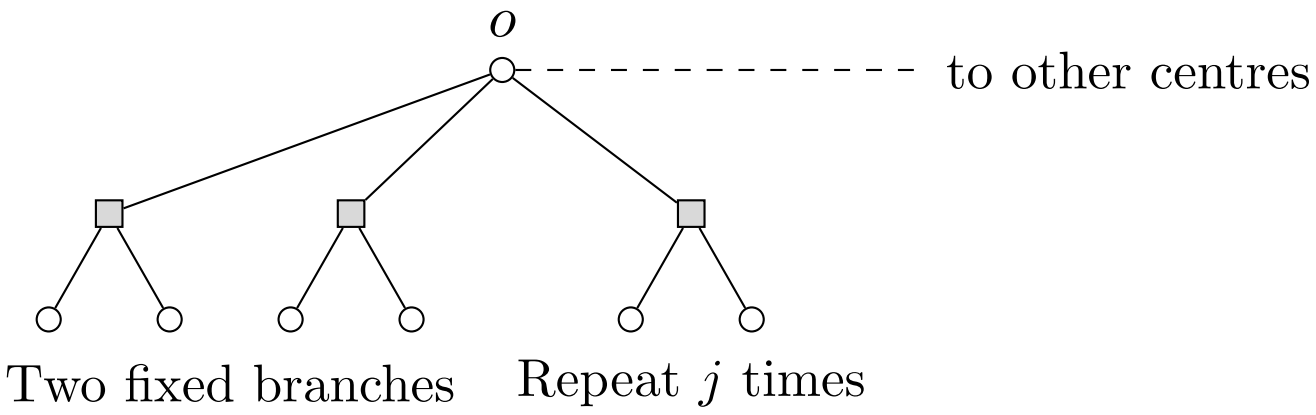

For integers $r\ge1$ and $j\ge0$, let
$\mathcal I=F\times\{1,\ldots,r\}$ be the set of test indices.
An index $p=(e,i)\in\mathcal I$ labels copy $i$ of the source edge $e\in F$.
Write $e_p=e$, viewed as a two-element subset of $X$.
Construct $G_{r,j}(J)$ as follows.
\begin{itemize}
\item Introduce a single connector $o$.
\item For each $x\in X$ introduce a choice
  vertex $x$, two \emph{anchors} $A_x,B_x$, and a \emph{shield} $D_x$.
  The anchors and shield are centres. Join both $x$ and $D_x$ to the
  two anchors.
\item For each $p\in\mathcal I$, introduce two test vertices $a_p,b_p$
  and a \emph{test centre} $T_p$. Put $C_p=\{T_p\}\cup\{D_y:y\in e_p\}$.
  For every $c\in C_p$, add the \emph{paired test edges} $ca_p$ and
  $cb_p$. Join $a_p$ also to both vertices of $e_p$.
\item Introduce $2+j$ spare centres.
\end{itemize}
Join $o$ to every centre and attach two leaves to each centre.
These are all the edges. Write $\mathcal C$ for the set of centres and
$\eta_j=3|X|+|\mathcal I|+2+j$ for its size. The order is
$n_j=3\eta_j+|X|+2|\mathcal I|+1$. Every vertex other than $o$ reaches
the connector through a centre, so the graph is connected.
Figure~\ref{fig:unified-gadget} shows the part associated with one test,
and Figure~\ref{fig:unified-spares} shows how the spare centres attach
to the connector.

\begin{figure}[!htb]
\centering
\begin{tikzpicture}[
  vertex/.style={circle,draw,fill=white,inner sep=1.6pt},
  centre/.style={rectangle,draw,fill=black!15,inner sep=2.5pt}]
  \node[vertex,label=above:{$x$}] (x) at (-3,1.5) {};
  \node[centre,label=left:{$A_x$}] (Ax) at (-3.8,0.4) {};
  \node[centre,label=above right:{$B_x$}] (Bx) at (-2.2,0.4) {};
  \node[centre,label=below:{$D_x$}] (Dx) at (-3,-1.2) {};
  \node[vertex,label=above:{$y$}] (y) at (3,1.5) {};
  \node[centre,label=above left:{$A_y$}] (Ay) at (2.2,0.4) {};
  \node[centre,label=right:{$B_y$}] (By) at (3.8,0.4) {};
  \node[centre,label=right:{$D_y$}] (Dy) at (3,-1.2) {};
  \node[vertex,label=above:{$a_p$}] (a) at (0,1.5) {};
  \node[centre,label=right:{$T_p$}] (T) at (0,-0.25) {};
  \node[vertex,label=below:{$b_p$}] (b) at (0,-2.2) {};
  \draw (x)--(Ax)--(Dx)--(Bx)--(x) (y)--(Ay)--(Dy)--(By)--(y);
  \draw (a)--(T)--(b) (a)--(Dx)--(b) (a)--(Dy)--(b);
  \draw[very thick] (a)--(x) (a)--(y);
\end{tikzpicture}
\caption{The portion of the gadget for a copy $p$ of the edge $xy$.
Squares are centres. Each centre's leaves and edge to the connector are
omitted. The thick edges account for the asymmetry of the test.}
\label{fig:unified-gadget}
\end{figure}
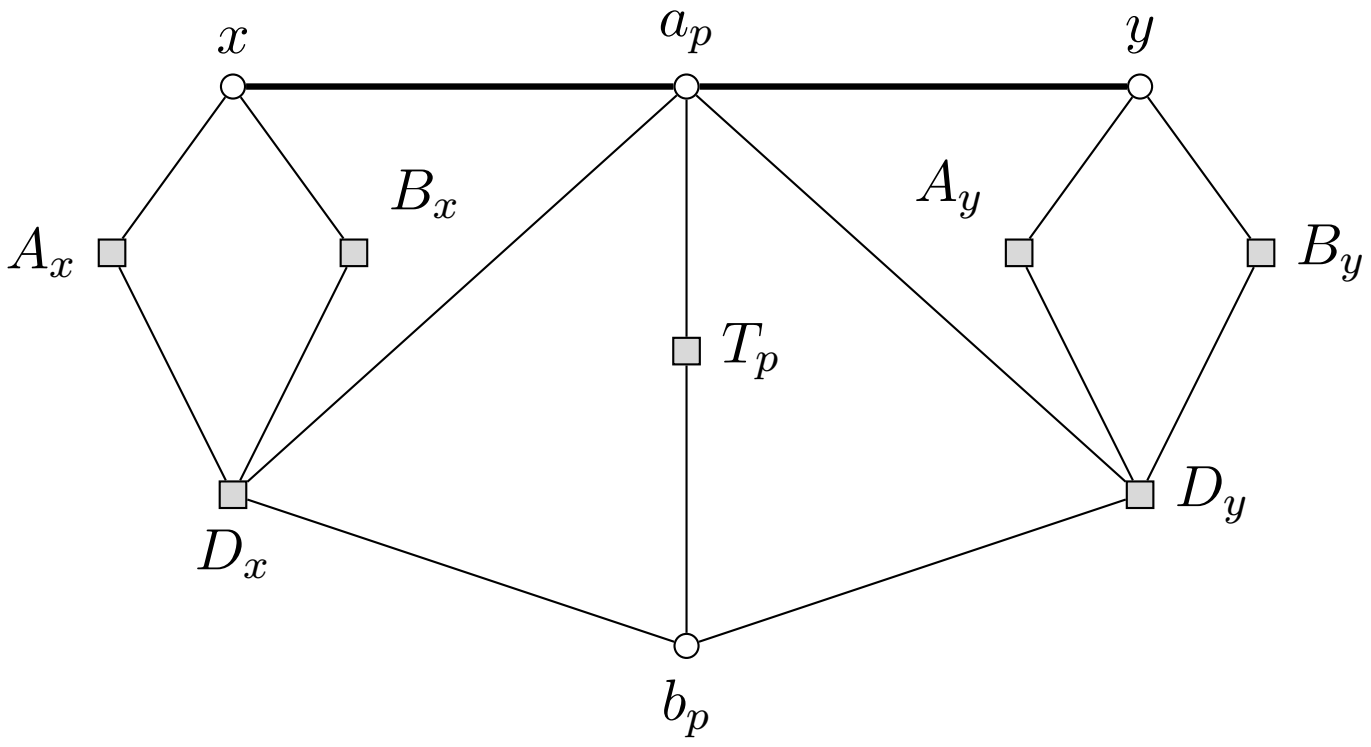

\begin{proposition}\label{prop:unified-resolving}
The resolving and edge resolving families of $G_{r,j}(J)$ coincide.
They consist of exactly the sets that contain at least one leaf at each
centre and a vertex from every test set $\{a_p,b_p\}\cup e_p$.
A set is mixed resolving exactly when it contains all leaves and a
vertex from every test set.
\end{proposition}

\begin{proof}
\emph{Necessity.} Let $\ell,\ell'$ be the two leaves of a centre $c$.
The distance from $\ell$ to an element that omits $\ell$ is one more than the distance
from $c$, since every path out of $\ell$ begins at $c$. The pairs
$\ell,\ell'$ and $c\ell,c\ell'$ are each distinguished only by
$\ell,\ell'$. The mixed pair $c,c\ell$ is distinguished only by $\ell$.
This forces the stated leaf conditions.

For every $p$, the pair $a_p,b_p$ and each pair of test edges $ca_p,cb_p$
with $c\in C_p$ have the same distinguishing set $\{a_p,b_p\}\cup e_p$.
Indeed, each neighbour of a choice vertex $y$ is adjacent to $D_y$.
For $w\ne y$, redirecting the last edge of a shortest $w$--$y$ path
to $D_y$ shows that $d(w,D_y)\le d(w,y)$. The neighbours of $b_p$
are the centres in $C_p$, and $a_p$ has the two additional neighbours
in $e_p$. Thus $d(w,a_p)=d(w,b_p)$ for $w\notin\{a_p,b_p\}\cup e_p$.
Taking the minimum with $d(w,c)$ gives equal distances to the paired
edges as well. Each test vertex has distance zero to its own element
and positive distance to the other. Each $y\in e_p$ is adjacent to
$a_p$ and has distance at least two to $b_p$ and every $c\in C_p$,
so $y$ also distinguishes each pair. This forces the test condition.

\emph{Leaf-free elements.} Suppose $S$ satisfies the leaf and test
conditions. An element is \emph{leaf-free} if it contains no leaf. For
such an element $\alpha$, a selected leaf at $c$ sees $\alpha$ at
distance $1+d(c,\alpha)$. This lets $S$ distinguish elements whose
$Z$ or $U$ sets differ, where
\[
Z(\alpha)=\{c\in\mathcal C:d(c,\alpha)=0\},
\qquad
U(\alpha)=\{c\in\mathcal C:d(c,\alpha)\le1\}.
\]
For an edge, these sets are the unions of the corresponding sets for
its endpoints. The centres in $Z(\alpha)$ are precisely those that
$\alpha$ contains. If $Z$ has two centres, they are the endpoints
of $\alpha$. If $Z=\{c\}$, the vertex $c$ and the possible edges at
$c$ give the following additions to $U(c)$.
\begin{center}
\begin{tabular}{@{}ll@{}}
\toprule
Element $\alpha$ with $Z(\alpha)=\{c\}$ & $U(\alpha)\setminus U(c)$ \\
\midrule
Vertex $c$ & $\varnothing$ \\
Connector edge $oc$ & $\mathcal C\setminus U(c)$ \\
Edge $cx$, where $c\in\{A_x,B_x\}$ & $\{A_x,B_x\}\setminus\{c\}$ \\
Edge $ca_p$ or $cb_p$, where $c\in C_p$ & $C_p\setminus U(c)$ \\
\bottomrule
\end{tabular}
\end{center}
The connector edge adds a spare centre other than $c$. In the last
row, if $c=T_p$ the added centres are the shields in $C_p$. If $c$ is
a shield, the added test centre $T_p$ identifies $p$.

If $Z$ is empty, a spare centre in $U$ identifies the connector $o$.
Otherwise, a test centre $T_p$ in $U$ identifies the copy $p$.
With no anchors in $U$, the element is $a_p$ or $b_p$. If $U$ also
contains the anchors $A_y,B_y$, the element is the edge $a_py$.
If $U$ contains neither a spare centre nor a test centre, the
element is a choice vertex, identified by its two anchors.

Thus different leaf-free elements either form one of the test pairs or
differ at distance zero or one from some centre. In the latter case
both leaves of that centre distinguish them. In the former case the
test condition supplies a distinguishing vertex.

\emph{Vertex or edge pairs involving a leaf.} At least one of $\ell,\ell'$
is selected. Either leaf distinguishes the two leaves at $c$, and either
distinguishes their pendant edges. For any other vertex pair $\ell,v$,
the leaf $\ell$ distinguishes it if selected. The other leaf $\ell'$
distinguishes it unless $d(c,v)=1$, in which case $v$ is a non-leaf
neighbour of $c$. For any other edge pair $c\ell,f$, the leaf $\ell$
again distinguishes it if selected. The other leaf distinguishes it
unless $d(c,f)=0$, in which case $f=cv$ for a non-leaf neighbour $v$ of $c$.

Both exceptions are handled by a centre $c'$ with
$d(c',v)<d(c',c)$. If $v$ is a centre, take $c'=v$. If $v=o$, take
a spare centre other than $c$. If $v$ is a choice vertex, take its
other anchor. If $v$ is a test vertex, take $T_p$ when $c$ is a
shield and a shield in $C_p$ when $c=T_p$. In the last three cases
$c'$ is adjacent to $v$ and is distinct from and non-adjacent to $c$.
The distance inequality separates $\ell$ from $v$ and $c\ell$ from
$cv$ at $c'$. Both leaves of $c'$ distinguish the pairs as well.

\emph{Mixed pairs involving a leaf.} Both leaves at each centre are
selected. A leaf $\ell$ distinguishes an element that
contains it from every element that omits it. The two distinct
elements containing $\ell$ are $\ell$ and $c\ell$, and $\ell'$
distinguishes those.
\end{proof}

\subsection{Counting all resolving sets}

For standard resolution, hardness of the total count also follows from
the construction of Bergougnoux, Defrain, and Mc Inerney for enumerating
inclusion-minimal resolving sets~\cite[Section~3]{BergougnouxDefrainMcInerney2025}.
Let the source hypergraph have $s$ vertices, $m$ hyperedges, and $\tau$
transversals, and let the construction have $b$ required twin pairs.
Every resolving set meets each required twin pair. The selected twin vertices alone distinguish all pairs except the test pair for each hyperedge. A vertex distinguishes the test pair for a hyperedge $E$ if and only if it belongs to one of the two test cliques or to $E$. Hence the graph has
\[
  3^{b}\bigl((2^{2m}-1)\,2^{s}+\tau\bigr)
\]
resolving sets. To meet the size assumptions of the construction, append
singleton hyperedges on fresh vertices and then isolated vertices; the
singleton hyperedges force their vertices and each isolated vertex
doubles~$\tau$. For a source graph, the transversals are its vertex covers.

For $Y\subseteq X$, let $h(Y)$ be the number of source edges meeting
$Y$. Fixing the chosen subset $Y$ of the choice vertices leaves four
choices for the subset of $\{a_p,b_p\}$ when $e_p$ meets $Y$ and three
otherwise. At each centre there are three nonempty leaf subsets for
standard or edge resolution and one for mixed resolution. The centres
and the connector are freely chosen. Consequently, if $\beta_\ast=3$ for the
standard or edge notion and $\beta_\ast=1$ for the mixed notion, then
\begin{equation}\label{eq:unified-total}
\begin{aligned}
\mathcal R_{G_{r,j}(J)}^\ast(1)
  &=2^{\eta_j+1}\beta_\ast^{\eta_j}
    \sum_{Y\subseteq X}4^{r h(Y)}3^{|\mathcal I|-r h(Y)}\\
  &=2^{\eta_j+1}\beta_\ast^{\eta_j}4^{|\mathcal I|}
    \sum_{Y\subseteq X}\left(\frac{3}{4}\right)^{|\mathcal I|-r h(Y)}.
\end{aligned}
\end{equation}
Set $r=3|X|+1$ and $j=0$. Since $|\mathcal I|=r|F|$, dividing
\eqref{eq:unified-total} by its common factor gives
\[
Q:=\frac{\mathcal R_{G_{r,0}(J)}^\ast(1)}
     {2^{\eta_0+1}\beta_\ast^{\eta_0}4^{|\mathcal I|}}
=\sum_{Y\subseteq X}\left(\frac{3}{4}\right)^{r(|F|-h(Y))}.
\]
Each cover contributes $1$, and each non-cover contributes a positive
term of at most $(3/4)^r$. Since $X$ itself is a cover, there are fewer
than $2^{|X|}$ non-covers. Their total contribution $\varepsilon$ satisfies
\[
0\le\varepsilon<2^{|X|}\left(\frac34\right)^r
=2^{|X|}\left(\frac34\right)^{3|X|+1}
=\frac34\left(\frac{27}{32}\right)^{|X|}<1.
\]
Thus
\[
\operatorname{VC}(J)\le Q=\operatorname{VC}(J)+\varepsilon
<\operatorname{VC}(J)+1.
\]
The lower bound is attained exactly when $F=\varnothing$. If $F$ is
nonempty, the empty set contributes a positive term to $\varepsilon$.
Hence $\lfloor Q\rfloor=\operatorname{VC}(J)$, so one oracle value
suffices. The graph and
all integers in the division have polynomial size.

\subsection{Counting sets of a specified size}

The classical reductions from \textsc{3-SAT} for standard, edge, and
mixed metric
dimension~\cite{KhullerRaghavachariRosenfeld1996,KelencTratnikYero2018,KelencKuziakTaranenkoYero2017}
also give hardness of counting resolving sets of a specified size, after
some normalization. Assume that every clause has three distinct variables
and that every variable occurs in some clause. The second assumption is
needed only for the mixed construction, where an unused variable creates an
extra leaf. With $s$ variables and $m$
clauses, each satisfying assignment then corresponds to $2^{s+m}$,
$2^{s+2m}$, and $1$ resolving sets of the target size, respectively. The
reduction below does not use these constructions.

Given a source graph $J_0$, attach one new private pendant vertex to each
of its vertices to form $J$. If $\nu=|V(J_0)|$, a cover of $J$ must choose at
least one endpoint of each of the $\nu$ private edges, and taking all
original vertices achieves this bound. A cover of size $\nu$ chooses
one endpoint of every private edge, and the original vertices it
chooses form a cover of $J_0$. This is a bijection, since choosing a
cover of $J_0$ determines all pendant choices.

Use $G=G_{2,0}(J)$. Two copies make an uncovered edge require two test
vertices. With one copy, a test vertex can stand in for a choice endpoint
at the same cost, so the choice vertices of a minimum $\ast$-resolving set
can leave a source edge uncovered.

Put $L_\ast=\eta_0$ for the standard or edge notion and
$L_\ast=2\eta_0$ for the mixed notion. Let $Y\subseteq V(J)$ be the
choice vertices in an $\ast$-resolving set, and let $m_{\mathrm{miss}}$
be the number of source edges missing $Y$. The set contains at least
$L_\ast$ leaves and $2m_{\mathrm{miss}}$ test
vertices. Adding an endpoint of each uncovered edge to $Y$ makes a
cover of $J$, so $|Y|+m_{\mathrm{miss}}\ge\nu$. The set therefore has
size at least
\[
L_\ast+|Y|+2m_{\mathrm{miss}}\ge L_\ast+\nu+m_{\mathrm{miss}}.
\]
Equality with $L_\ast+\nu$ holds exactly when the choice vertices
form a cover of size $\nu$ and the remaining vertices are the
required leaves, with exactly $L_\ast$ of them. To attain this bound,
choose all $\nu$ original vertices of $J_0$, which cover every edge of
$J$, and choose one leaf at each centre for standard or edge resolution,
or both leaves for mixed resolution. Proposition~\ref{prop:unified-resolving}
shows that this set resolves. Hence the minimum size is $k=L_\ast+\nu$, and
\[
R_k^\ast(G)=
\begin{cases}
2^{\eta_0}\operatorname{VC}(J_0),&\text{standard or edge},\\
\operatorname{VC}(J_0),&\text{mixed}.
\end{cases}
\]
One coefficient query at this known minimum size recovers
$\operatorname{VC}(J_0)$.

\subsection{Recovering a count from expected stopping times}

Fix $J$ and set $r=3|X|+1$ as in the total-count reduction. We recover
the total resolving-set count on $G_{r,0}(J)$ by querying expectations
on $G_{r,j}(J)$ for several values of $j$. For a graph $G$, let $S_u$
include each vertex independently with probability $1-u$.
Each extra spare branch in Figure~\ref{fig:unified-spares} contributes
the factor
\[
\omega(u)=
\begin{cases}
1-u^2,&\text{standard or edge},\\
(1-u)^2,&\text{mixed}.
\end{cases}
\]
to the resolution probability, since $\omega(u)$ is the probability
of satisfying that branch's leaf requirement.
Let $q=|X|+2|\mathcal I|$ be the number of choice and test vertices.
The probability $\psi(u)$ of meeting every test set
depends only on these $q$ vertices and is therefore a polynomial of
degree at most $q$, with $\psi(0)=1$. It is common to all the query
graphs. By Proposition~\ref{prop:unified-resolving}, the resolution
probability on $G_{r,j}(J)$ is $\omega(u)^{\eta_j}\psi(u)$.

When $u=1/2$, every subset of vertices is equally likely. Thus to count the resolving sets of $G_{r,0}(J)$ it suffices to determine $\psi(1/2)$. We show how to recover the entire polynomial $\psi$ from the expectations for different values of $j$.

Define the linear functional $\mathsf L$ on $\mathbb Q[u]$ by
$\mathsf L(u^k)=1/(k+1)$. For $x>0$ and $t\ge0$, we use
\[
B_t(x):=\sum_{h=0}^{t}(-1)^h\binom{t}{h}\frac{1}{x+h}
=\frac{t!}{(x)_{t+1}},
\qquad (x)_s=\prod_{i=0}^{s-1}(x+i).
\]
Both sides equal $1/x$ at $t=0$ and satisfy
$B_{t+1}(x)=B_t(x)-B_t(x+1)$. This follows from Pascal's identity
for the sum and cancellation for the product.

For a graph $G$ of order $n$, a particular $k$-set occurs with probability
$(1-u)^k u^{n-k}$. The full set resolves, so the polynomial
$(1-\Prb[S_u\in\mathcal R_G^\ast])/u$ has one term
$(1-u)^k u^{n-k-1}$ for each non-resolving $k$-set. Its contribution
under $\mathsf L$ is $k!/(n-k)_{k+1}=1/(n\binom{n-1}{k})$.
Thus the closed formula in Section~\ref{subsec:poly} gives
\begin{equation}\label{eq:unified-algebraic}
\mathsf L\!\left(\frac{1-\Prb[S_u\in\mathcal R_G^\ast]}{u}\right)
=\sum_{k=0}^{n-1}\frac{N_k^\ast(G)}{n\binom{n-1}{k}}
=\frac{\pdim_\ast(G)}{n}.
\end{equation}

Put $\delta(u)=(1-\psi(u))/u$, a polynomial of degree at most $q-1$.
For $j=0,\dots,q-1$, query $f_\ast(G_{r,j}(J))$ and divide by $n_j!$ to
obtain $\pdim_\ast(G_{r,j}(J))/n_j$. By~\eqref{eq:unified-algebraic},
subtracting the term for the leaves alone gives
\begin{equation}\label{eq:unified-profile-queries}
\frac{\pdim_\ast(G_{r,j}(J))}{n_j}
-\mathsf L\!\left(\frac{1-\omega(u)^{\eta_j}}{u}\right)
=\mathsf L\bigl(\omega(u)^{\eta_j}\delta(u)\bigr).
\end{equation}
The leaf term is computed by expanding $\omega(u)^{\eta_j}$ and applying
$\mathsf L$ term by term. Equation~\eqref{eq:unified-profile-queries}
gives $q$ linear equations for the coefficients of $\delta$.

\emph{Standard and edge resolution.} In the basis $u^k$, for $0\le k<q$,
the matrix has entries
\[
M_{jk}=\mathsf L\bigl(u^k(1-u^2)^{\eta_j}\bigr)
=\frac{\eta_j!}{2(x_k)_{\eta_j+1}},
\qquad x_k=\frac{k+1}{2},
\]
by the alternating binomial identity. Multiply row $j$ by $2/\eta_j!$
and column $k$ by $(x_k)_{\eta_0+q}$. The resulting row $j$ evaluates the
monic polynomial $\prod_{h=\eta_j+1}^{\eta_0+q-1}(x+h)$ at the $q$
distinct points $x_k$. These polynomials have degrees $q-1-j$, so they
form a basis for polynomials of degree less than $q$. Evaluation at the
$q$ distinct points is injective, which proves invertibility.

\emph{Mixed resolution.} In the basis $(1-u)^k$, for $0\le k<q$, the
entry is $\mathsf L((1-u)^{2\eta_j+k})=1/(2\eta_j+k+1)$. This is a
Cauchy matrix. If a vector $(a_k)$ is in its kernel, the rational function
$\sum_{k=0}^{q-1}a_k/(z+k)$ vanishes at the $q$ distinct points
$2\eta_j+1$. Clearing denominators gives a polynomial of degree at most
$q-1$, so it vanishes identically. Evaluating that polynomial at $z=-k$
then gives $a_k=0$ for each $k$.

The query graphs have polynomial order, and the scaled answers have
polynomial bit length by~\eqref{eq:scaled-pdim}. The matrix entries
and leaf terms are computable in polynomial time by the displayed
formulas using binomial coefficients and rational arithmetic of
polynomial bit length. Exact Gaussian elimination therefore
recovers $\delta$ in polynomial time~\cite{Edmonds1967}. From $\delta$,
evaluate $\psi(1/2)=1-\tfrac12\delta(1/2)$. At $u=1/2$ every vertex subset
is equally likely, so the count on the graph with $j=0$ is
\[
\mathcal R_{G_{r,0}(J)}^\ast(1)
=2^{n_0}\omega(1/2)^{\eta_0}\psi(1/2).
\]
Applying the division and floor from~\eqref{eq:unified-total} recovers
the number of vertex covers. This proves hardness in
part~\textup{(i)} of Theorem~\ref{thm:sharp-p}.

\FloatBarrier

\section{Open problems}\label{sec:open}

\subsection*{The mixed minimum}

By Theorem~\ref{thm:extremal-std} and Proposition~\ref{prop:extremal-edge}, the
path is the unique minimizer of $\pdim$ and $\pdim_e$. For the mixed notion
the path is far from minimal (Example~\ref{ex:c4-p4}), and the computations
point to the cycle.

\begin{conjecture}\label{conj:mixed-min}
For every connected graph $G$ of order $n\ge4$,
$\pdim_m(G)\ge\pdim_m(C_n)$, with equality only for $G\cong C_n$.
\end{conjecture}

We verified Conjecture~\ref{conj:mixed-min} by exhaustive computation over all
connected graphs of order $4\le n\le9$.

\begin{figure}[H]
\centering
\begin{tikzpicture}[scale=0.8,every node/.style={circle,draw,inner sep=1.3pt,font=\small}]
\node (v0) at (90:1.5) {$0$};
\node (v1) at (30:1.5) {$1$};
\node (v2) at (-30:1.5) {$2$};
\node (v3) at (-90:1.5) {$3$};
\node (v4) at (-150:1.5) {$4$};
\node (v5) at (150:1.5) {$5$};
\node (v6) at (0,0) {$6$};
\draw (v0)--(v1)--(v2)--(v3)--(v4)--(v5)--(v0);
\draw (v6)--(v0) (v6)--(v2) (v6)--(v4);
\end{tikzpicture}
\caption{The graph $G_7$ used in the mixed-profile comparison with $C_7$.}
\label{fig:g7}
\end{figure}
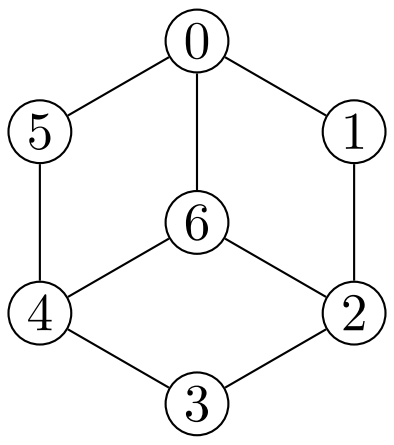

The natural strategy of Lemma~\ref{lem:monotone}, namely showing
$N_k^m(G)\ge N_k^m(C_n)$ for all $k$, cannot work in general. The counts at
$k=0,1$ agree for all connected graphs, but at $k=2$ the path has
$N_2^m(P_n)=\binom n2-1<\binom n2=N_2^m(C_n)$
(Proposition~\ref{prop:mixed-low-levels}), and
Proposition~\ref{prop:hypercube} below gives a failure at a high level for
every order $2^d$ with $d\ge5$. Even among small graphs the comparison is not
coefficientwise: let $G_7$ be obtained from the cycle $0\,1\,2\,3\,4\,5$ by
adding a vertex $6$ adjacent to $0,2,4$, as in Figure~\ref{fig:g7}. Then
\begin{align*}
\mathcal R^m_{G_7}(z)&=5z^3+29z^4+21z^5+7z^6+z^7,\\
\mathcal R^m_{C_7}(z)&=14z^3+28z^4+21z^5+7z^6+z^7,
\end{align*}
so $G_7$ has one more mixed resolving $4$-set than $C_7$ but nine fewer
triples, and
\[
\pdim_m(G_7)-\pdim_m(C_7)=\frac{9}{\binom63}-\frac1{\binom64}=\frac{23}{60}>0 .
\]
In our computations for $4\le n\le9$, this is the only graph with
$R_k^m(G)>R_k^m(C_n)$ for some $k\ge3$. Thus coefficientwise comparison with
the cycle does not suffice to prove Conjecture~\ref{conj:mixed-min}.

For the high-level failure, let $Q_d$ be the graph on $\{0,1\}^d$ whose
adjacent vertices differ in exactly one coordinate; its order is $n=2^d$.

\begin{proposition}\label{prop:hypercube}
For every $d\ge5$, neither of $\mathcal R^m_{Q_d}$ and $\mathcal R^m_{C_{2^d}}$
dominates the other coefficientwise:
\[
R_3^m(Q_d)=0<R_3^m(C_{2^d}),
\qquad
N^m_{2^{d-1}}(Q_d)=d(d+1)<2^d=N^m_{2^{d-1}}(C_{2^d}).
\]
\end{proposition}

\begin{proof}
\emph{Triples and the cycle.} If $\{x,y,z\}$ is mixed resolving, then $x$
and its incident edges are all at distance $0$ from $x$, and each of the
other landmarks $s$ takes only the values $d(s,x)$ and $d(s,x)-1$ on them.
So these $1+\deg(x)$ elements have at most $4$ codes, and $\deg(x)\le3$. As
$Q_d$ is $d$-regular, $R_3^m(Q_d)=0$, while $C_{2^d}$ has geodesic triples.
The cycle count $N^m_{2^{d-1}}(C_{2^d})=2^d$ is the case $n=2^d$,
$k=2^{d-1}$ of~\eqref{eq:cycle-mixed-profile}.

\emph{Coordinate encoding.} Identify $V(Q_d)$ with $\{0,1\}^d$ and edges
with words in $\{0,1,\ast\}^d$ with one free coordinate $\ast$; the distance
from a vertex to an element is the number of fixed coordinates of the
element in which they disagree. Write $\oplus$ for addition modulo $2$. For
two distinct elements $X,Y$ let $E(X,Y)=\{s:d(s,X)=d(s,Y)\}$, and let $r$ be
the number of coordinates fixed in both $X$ and $Y$ in which they disagree.
A set is mixed non-resolving if and only if it lies in some $E(X,Y)$.

\emph{Distance differences.} For $s$ uniform in $\{0,1\}^d$, the difference
$d(s,X)-d(s,Y)$ is a sum of $r$ independent uniform $\pm1$ terms and, in two
cases, one further independent term. For two vertices or two parallel edges
there is no further term, and $r\ge1$; then $|E(X,Y)|/2^d$ is
$2^{-r}\binom r{r/2}$ for even $r$ and $0$ for odd $r$. For a vertex and an
edge the further term is uniform on $\{0,1\}$, and for two non-parallel edges
it is the difference of two independent such terms; in both cases
$|E(X,Y)|/2^d=2^{-r-1}\binom r{\lfloor r/2\rfloor}$.

\emph{Equality and count.} Hence $|E(X,Y)|\le2^{d-1}$, with equality exactly
when $r=2$ in the first case and $r=0$ in the other two. These equalizers
are the $2d$ sets $\{s:s_i=b\}$ and the $2\binom d2$ sets
$\{s:s_i\oplus s_j=b\}$. A non-resolving set of size $2^{d-1}$ lies in an
equalizer of that size and so equals one of these sets, and each of them is
non-resolving. Hence $N^m_{2^{d-1}}(Q_d)=2d+2\binom d2=d(d+1)$, and
$d(d+1)<2^d$ for $d\ge5$.
\end{proof}

\FloatBarrier

\subsection*{Further questions}

Worley~\cite[Section~3]{worley2026probabilistic} proposed the analysis of
grids as a direction for further study.

\begin{question}
Is there a closed form for $\pdim_\ast(P_a\,\square\,P_b)$? For the standard
notion, every pair of adjacent corners resolves $P_a\,\square\,P_b$, so the
difficulty lies in counting the non-resolving sets.
\end{question}

\begin{question}
How do $\pdim$, $\pdim_e$, and $\pdim_m$ change under local operations such
as deleting a bridge, adding a vertex, or adding an edge?
\end{question}

\begin{question}
Theorem~\ref{thm:tree-std} expresses $\pdim(T)$ through a product over the
exterior major vertices. Is there a simpler closed form, or sharp bounds in
terms of the numbers and lengths of the terminal branches?
\end{question}

\begin{question}
Which graphs of order $n$ minimize and maximize $\Var(M^\ast)$? For the
standard notion, $K_n$ and $K_{1,n-1}$ have the same variance
$\sum_{i=1}^{n-2}\frac{ni}{(n-i)^2}$, and small cases suggest that they are
the maximizers.
\end{question}

\section*{Declaration of generative AI and AI-assisted technologies}
During the preparation of this work the authors used Codex, Cursor, and
Claude Code to assist with developing the Lean formalization and the code for the
computational experiments, and with editing the manuscript. The authors
reviewed all results and text and take full responsibility for the content
of the publication.

\bibliographystyle{abbrvurl}
\bibliography{library}

\begin{thebibliography}{10}

\bibitem{AliSalmanHuang2016}
F.~Ali, M.~Salman, and S.~Huang.
\newblock On the commuting graph of dihedral group.
\newblock {\em Communications in Algebra}, 44(6):2389--2401, 2016.
\newblock \href {https://doi.org/10.1080/00927872.2015.1053488}
  {\path{doi:10.1080/00927872.2015.1053488}}.

\bibitem{BergougnouxDefrainMcInerney2025}
B.~Bergougnoux, O.~Defrain, and F.~Mc~Inerney.
\newblock Enumerating minimal solution sets for metric graph problems.
\newblock {\em Algorithmica}, 87:712--735, 2025.
\newblock \href {https://doi.org/10.1007/s00453-025-01300-4}
  {\path{doi:10.1007/s00453-025-01300-4}}.

\bibitem{Boutin2006}
D.~L. Boutin.
\newblock Identifying graph automorphisms using determining sets.
\newblock {\em The Electronic Journal of Combinatorics}, 13:R78, 2006.
\newblock \href {https://doi.org/10.37236/1104} {\path{doi:10.37236/1104}}.

\bibitem{Boutin2009}
D.~L. Boutin.
\newblock Determining sets, resolving sets, and the exchange property.
\newblock {\em Graphs and Combinatorics}, 25(6):789--806, 2009.
\newblock \href {https://doi.org/10.1007/s00373-010-0880-6}
  {\path{doi:10.1007/s00373-010-0880-6}}.

\bibitem{CaceresGarijoPuertasSeara2010}
J.~C{\'a}ceres, D.~Garijo, M.~L. Puertas, and C.~Seara.
\newblock On the determining number and the metric dimension of graphs.
\newblock {\em The Electronic Journal of Combinatorics}, 17:R63, 2010.
\newblock \href {https://doi.org/10.37236/335} {\path{doi:10.37236/335}}.

\bibitem{ChakrabortyFoucaudHakanen2025}
D.~Chakraborty, F.~Foucaud, and A.~Hakanen.
\newblock Distance-based (and path-based) covering problems for graphs of given
  cyclomatic number.
\newblock {\em Discrete Mathematics}, 348(11):114595, 2025.
\newblock \href {https://doi.org/10.1016/j.disc.2025.114595}
  {\path{doi:10.1016/j.disc.2025.114595}}.

\bibitem{ChartrandErohJohnsonOellermann2000}
G.~Chartrand, L.~Eroh, M.~A. Johnson, and O.~R. Oellermann.
\newblock Resolvability in graphs and the metric dimension of a graph.
\newblock {\em Discrete Applied Mathematics}, 105(1--3):99--113, 2000.
\newblock \href {https://doi.org/10.1016/S0166-218X(00)00198-0}
  {\path{doi:10.1016/S0166-218X(00)00198-0}}.

\bibitem{Edmonds1967}
J.~Edmonds.
\newblock Systems of distinct representatives and linear algebra.
\newblock {\em Journal of Research of the National Bureau of Standards},
  71B(4):241--245, 1967.
\newblock \href {https://doi.org/10.6028/jres.071B.033}
  {\path{doi:10.6028/jres.071B.033}}.

\bibitem{ErwinHarary2006}
D.~Erwin and F.~Harary.
\newblock Destroying automorphisms by fixing nodes.
\newblock {\em Discrete Mathematics}, 306(24):3244--3252, 2006.
\newblock \href {https://doi.org/10.1016/j.disc.2006.06.004}
  {\path{doi:10.1016/j.disc.2006.06.004}}.

\bibitem{Geneson2025Prompt}
J.~Geneson.
\newblock Prompt-to-problems in graph theory: Generating novel open problems on
  metric dimension.
\newblock Preprint, Nov. 2025.
\newblock \href {https://doi.org/10.13140/RG.2.2.18774.92486}
  {\path{doi:10.13140/RG.2.2.18774.92486}}.

\bibitem{GhalavandKlavzarTavakoliYero2023}
A.~Ghalavand, S.~Klav{\v z}ar, M.~Tavakoli, and I.~G. Yero.
\newblock On mixed metric dimension in subdivision, middle, and total graphs.
\newblock {\em Quaestiones Mathematicae}, 46(12):2517--2527, 2023.
\newblock \href {https://doi.org/10.2989/16073606.2023.2169206}
  {\path{doi:10.2989/16073606.2023.2169206}}.

\bibitem{GraiaHuangZhou2026}
O.~Graia, C.~Huang, and A.~Zhou.
\newblock Probabilistic fault-tolerant metric dimension.
\newblock Talk slides, Sixteenth Annual Fall-Term {MIT} {PRIMES} Conference,
  Oct. 2026.
\newblock URL:
  \url{https://math.mit.edu/research/highschool/primes/conference/conf-2026.html}.

\bibitem{HararyMelter1976}
F.~Harary and R.~A. Melter.
\newblock On the metric dimension of a graph.
\newblock {\em Ars Combinatoria}, 2:191--195, 1976.

\bibitem{HayatKhanZhong2022}
S.~Hayat, A.~Khan, and Y.~Zhong.
\newblock On resolvability- and domination-related parameters of complete
  multipartite graphs.
\newblock {\em Mathematics}, 10(11):1815, 2022.
\newblock \href {https://doi.org/10.3390/math10111815}
  {\path{doi:10.3390/math10111815}}.

\bibitem{HernandoMoraPelayoSearaWood2010}
C.~Hernando, M.~Mora, I.~M. Pelayo, C.~Seara, and D.~R. Wood.
\newblock Extremal graph theory for metric dimension and diameter.
\newblock {\em The Electronic Journal of Combinatorics}, 17:R30, 2010.
\newblock \href {https://doi.org/10.37236/302} {\path{doi:10.37236/302}}.

\bibitem{KelencKuziakTaranenkoYero2017}
A.~Kelenc, D.~Kuziak, A.~Taranenko, and I.~G. Yero.
\newblock Mixed metric dimension of graphs.
\newblock {\em Applied Mathematics and Computation}, 314:429--438, 2017.
\newblock \href {https://doi.org/10.1016/j.amc.2017.07.027}
  {\path{doi:10.1016/j.amc.2017.07.027}}.

\bibitem{KelencMasaToshiSkrekovskiYero2023}
A.~Kelenc, A.~T. Masa~Toshi, R.~{\v{S}}krekovski, and I.~G. Yero.
\newblock On metric dimensions of hypercubes.
\newblock {\em Ars Mathematica Contemporanea}, 23:P2.08, 2023.
\newblock \href {https://doi.org/10.26493/1855-3974.2568.55c}
  {\path{doi:10.26493/1855-3974.2568.55c}}.

\bibitem{KelencTratnikYero2018}
A.~Kelenc, N.~Tratnik, and I.~G. Yero.
\newblock Uniquely identifying the edges of a graph: The edge metric dimension.
\newblock {\em Discrete Applied Mathematics}, 251:204--220, 2018.
\newblock \href {https://doi.org/10.1016/j.dam.2018.05.052}
  {\path{doi:10.1016/j.dam.2018.05.052}}.

\bibitem{KemenySnell1960}
J.~G. Kemeny and J.~L. Snell.
\newblock {\em Finite {M}arkov Chains}.
\newblock Van Nostrand, Princeton, NJ, 1960.

\bibitem{Khasraw2021}
S.~M.~S. Khasraw.
\newblock On intersection graph of dihedral group.
\newblock {\em Journal of Mathematical and Computational Science},
  11(6):6714--6728, 2021.
\newblock \href {https://doi.org/10.28919/jmcs/6284}
  {\path{doi:10.28919/jmcs/6284}}.

\bibitem{KhullerRaghavachariRosenfeld1996}
S.~Khuller, B.~Raghavachari, and A.~Rosenfeld.
\newblock Landmarks in graphs.
\newblock {\em Discrete Applied Mathematics}, 70(3):217--229, 1996.
\newblock \href {https://doi.org/10.1016/0166-218X(95)00106-2}
  {\path{doi:10.1016/0166-218X(95)00106-2}}.

\bibitem{KuziakYero2021Survey}
D.~Kuziak and I.~G. Yero.
\newblock Metric dimension related parameters in graphs: A survey on
  combinatorial, computational and applied results.
\newblock arXiv:2107.04877, 2021.

\bibitem{Lu2026LeanPDim}
H.~Lu.
\newblock Probabilistic metric dimension: {Lean} formalization.
\newblock GitHub repository, 2026.
\newblock URL: \url{https://github.com/Lst0621/prob_metric_dim_proof}.

\bibitem{PeterinYero2020}
I.~Peterin and I.~G. Yero.
\newblock Edge metric dimension of some graph operations.
\newblock {\em Bulletin of the Malaysian Mathematical Sciences Society},
  43:2465--2477, 2020.
\newblock \href {https://doi.org/10.1007/s40840-019-00816-7}
  {\path{doi:10.1007/s40840-019-00816-7}}.

\bibitem{ProvanBall1983}
J.~S. Provan and M.~O. Ball.
\newblock The complexity of counting cuts and of computing the probability that
  a graph is connected.
\newblock {\em SIAM Journal on Computing}, 12(4):777--788, 1983.
\newblock \href {https://doi.org/10.1137/0212053} {\path{doi:10.1137/0212053}}.

\bibitem{SalmanChaudhryJavaid2014}
M.~Salman, M.~A. Chaudhry, and I.~Javaid.
\newblock The resolving polynomial of a graph.
\newblock Manuscript, available at
  \url{https://www.researchgate.net/publication/264713809}, 2014.

\bibitem{SaputroEtAl2009}
S.~W. Saputro, E.~T. Baskoro, A.~N.~M. Salman, and D.~Suprijanto.
\newblock The metric dimensions of a complete $n$-partite graph and its
  cartesian product with a path.
\newblock {\em Journal of Combinatorial Mathematics and Combinatorial
  Computing}, 71:283--293, 2009.

\bibitem{SedlarSkrekovski2021Mixed}
J.~Sedlar and R.~{\v S}krekovski.
\newblock Mixed metric dimension of graphs with edge disjoint cycles.
\newblock {\em Discrete Applied Mathematics}, 300:1--8, 2021.
\newblock \href {https://doi.org/10.1016/j.dam.2021.05.004}
  {\path{doi:10.1016/j.dam.2021.05.004}}.

\bibitem{Simon1975}
I.~Simon.
\newblock Piecewise testable events.
\newblock In {\em Automata Theory and Formal Languages, 2nd {GI} Conference},
  volume~33 of {\em Lecture Notes in Computer Science}, pages 214--222.
  Springer, 1975.
\newblock \href {https://doi.org/10.1007/3-540-07407-4_23}
  {\path{doi:10.1007/3-540-07407-4_23}}.

\bibitem{Slater1975}
P.~J. Slater.
\newblock Leaves of trees.
\newblock In {\em Proceedings of the Sixth Southeastern Conference on
  Combinatorics, Graph Theory, and Computing}, volume~14 of {\em Congressus
  Numerantium}, pages 549--559, 1975.

\bibitem{TillquistFrongilloLladser2023}
R.~C. Tillquist, R.~M. Frongillo, and M.~E. Lladser.
\newblock Getting the lay of the land in discrete space: A survey of metric
  dimension and its applications.
\newblock {\em SIAM Review}, 65(4):919--962, 2023.
\newblock \href {https://doi.org/10.1137/21M1409512}
  {\path{doi:10.1137/21M1409512}}.

\bibitem{Valiant1979}
L.~G. Valiant.
\newblock The complexity of computing the permanent.
\newblock {\em Theoretical Computer Science}, 8(2):189--201, 1979.
\newblock \href {https://doi.org/10.1016/0304-3975(79)90044-6}
  {\path{doi:10.1016/0304-3975(79)90044-6}}.

\bibitem{WildJansonWagnerLaurie2013}
M.~Wild, S.~Janson, S.~G. Wagner, and D.~Laurie.
\newblock Coupon collecting and transversals of hypergraphs.
\newblock {\em Discrete Mathematics \& Theoretical Computer Science},
  15(2):259--270, 2013.
\newblock \href {https://doi.org/10.46298/dmtcs.608}
  {\path{doi:10.46298/dmtcs.608}}.

\bibitem{worley2026probabilistic}
K.~Worley.
\newblock Probabilistic metric dimension.
\newblock Master's thesis, San Jos\'e State University, May 2026.
\newblock URL: \url{https://scholarworks.sjsu.edu/etd_theses/5772/}, \href
  {https://doi.org/10.31979/etd.r9xt-vmyn} {\path{doi:10.31979/etd.r9xt-vmyn}}.

\bibitem{YanYangYeh2007}
W.~Yan, B.-Y. Yang, and Y.-N. Yeh.
\newblock The behavior of {W}iener indices and polynomials of graphs under five
  graph decorations.
\newblock {\em Applied Mathematics Letters}, 20(3):290--295, 2007.
\newblock \href {https://doi.org/10.1016/j.aml.2006.04.010}
  {\path{doi:10.1016/j.aml.2006.04.010}}.

\bibitem{Zubrilina2018}
N.~Zubrilina.
\newblock On the edge dimension of a graph.
\newblock {\em Discrete Mathematics}, 341(7):2083--2088, 2018.
\newblock \href {https://doi.org/10.1016/j.disc.2018.04.010}
  {\path{doi:10.1016/j.disc.2018.04.010}}.

\end{thebibliography}

\end{document}